\documentclass[11pt]{amsart}
\usepackage{fullpage}
\usepackage{amsfonts}
\usepackage{latexsym}
\usepackage{amscd}
\usepackage{tikz}
\usepackage{amsmath}
\usepackage{amssymb}
\usepackage{graphicx}
\usepackage[mathscr]{eucal}
\usepackage{xypic}

\newtheorem{teo}{Theorem}[section]
\newtheorem{coro}[teo]{Corollary}
\newtheorem{lema}[teo]{Lemma}

\newtheorem{ejem}[teo]{Example}

\newtheorem{propo}[teo]{Proposition}
\newtheorem{defi}[teo]{Definition}

\newcommand{\N}{\mathbb{N}}

\def\cg{{\mathcal G}}
\def\cf{{\mathcal F}}
\def\cb{{\mathcal B}}

\def\nat{\mathbb{N}}

\def\R{\mathbb{R}}

\def\w1{\omega_1}

\begin{document}

\title{Filters on semigroups related to semigroup actions}

\author{S. Garc\'{\i}a-Ferreira}
\address{Centro de Ciencias Matem\'aticas, Universidad Nacional
Aut\'onoma de M\'exico, Antigua Carretera a Pátzcuaro n. 8701,
 Ex Hacienda San José de la Huerta
c. p. 58089, Morelia, Michoac\'an, M\'exico}
\email{sgarcia@matmor.unam.mx}

\author{Y. Z. Rodr\'{\i}iguez-L\'opez}
\address{Depto. de Matem\'aticas, Universidade de Bras\'{\i}lia, Bras\'{\i}lia, Brazil}
\email{zulibeth79@hotmail.com}

\thanks{The first listed author was supported by the research project PAPIIT grant no. IN-100122. }


\dedicatory{}


\begin{abstract}  Let $\mu: S \times X \to X$ be a semigroup action,  where $S$ is a semigroup and $X$ is a compact metric space. 
In the book \cite{rs}, the authors study the following properties for a  $\emptyset \neq \mathcal{F} \subseteq \mathcal{P}(S)$:
\begin{enumerate}
\item[$H_1$:]  For every  $F \in \mathcal{F}$ and  $s\in S$, there exists  $E\in \mathcal{F}$ such that  $sE\subseteq F$.

\item[$H_2$:]  For every  $F \in \mathcal{F}$ and  $s\in S$, there exists  $E\in \mathcal{F}$ such that  $Es\subseteq F$.

\item[$H_3$:]   For every $F\in \mathcal{F}$ and $s\in S$, there exists $E\in \mathcal{F}$ such that  $E\subseteq Fs$.

\item[$H_4$:]  For every $A\in \mathcal{F}$, For every $s\in S$, there exists $E\in \mathcal{F}$ such that  $E\subseteq sF$.
\end{enumerate}
The purpose of this paper is to define several  filters on $\N$ satisfying some (few or none) of the  $H$'s properties with respect to the semigroup $(\N,+)$. Also we give several  examples of filter properties like syndeticity and thickness. It is worthy to mention that one advantage of using filters on semigroup actions is that the corresponding $\omega$-limit sets are nonempty.  It is known that some recurrence like properties of semigroup actions  use special families of subsets of the semigroup.  In this direction, we use special filters to study some particular recurrence like properties and give some specific semigroup actions as examples and counterexamples. At the end of the paper, we introduce the notion of $s$-periodic point where the letter ``$s$'' is referred to syndeticity.
\end{abstract}

\maketitle

\section{Introduction}

In the book \cite{fu}, H. Furstenberg  established a link between the combinatorics of the semigroup of natural numbers $\N$ with the addition and  several types of recurrence and other dynamical properties. In particular, the so called  Furstenberg families have been a powerful  tool used to study recurrence.  For instance, Furstenberg families allow to generalize the Poincaré Recurrence  to  $\mathcal{F}$-recurrence where $\cf$ is a Furstenberg family on $\N$.  A connection with the combinatorics of $\N$, instead of just saying a point returns infinitely often, you may say that  the set of return times of the point  forms  a specific family of subsets of $\N$ like, for example,  a syndetic or a thick subset of $\N$. Years later,  E. Akin [1] extended the notion Furstenberg families on $\N$ to the setting of general monoid actions: We say that a family $\mathcal{A} \subseteq \mathcal{P}(X)$ is {\it Furstenberg} if whenever $A \subseteq B$ and $A \in \mathcal{A}$, then  
$B \in \mathcal{A}$.   Furstenberg families have been used in the determination of some $\omega$-limit sets. In particular,  the $\omega$-limit sets  have been used to find special closed invariant  subsets of the phase space of a semigroup action via certain families of subsets of the semigroup. In this direction, the following properties,  which have been introduced and studied in the paper \cite{bs} and  in the book \cite[Def. 1.9]{rs}, will provide special families of subsets of a semigroup which produce invariant and backward invariant $\omega$-limit sets.
\begin{defi}\label{hproperty} For a family  $\emptyset \neq \mathcal{F} \subseteq \mathcal{P}(S)$, we define:
\begin{enumerate}
\item[$H_1$:]  For every  $F \in \mathcal{F}$ and  for every $s\in S$, there exists  $E\in \mathcal{F}$ such that  $sE\subseteq F$.

\item[$H_2$:]  For every  $F \in \mathcal{F}$ and  for every  $s\in S$, there exists  $E\in \mathcal{F}$ such that  $Es\subseteq F$.

\item[$H_3$:]   For every $F\in \mathcal{F}$ and for every  $s\in S$, there exists $E\in \mathcal{F}$ such that  $E\subseteq Fs$.

\item[$H_4$:]  For every $A\in \mathcal{F}$ and for every $s\in S$, there exists $E\in \mathcal{F}$ such that  $E\subseteq sF$.
\end{enumerate}
\end{defi}
We point out that the use of arbitrary Furstenberg families one could get void $\omega$-limit sets (it is easy to find such examples). Instead, if we use filters the 
$\omega$-limit sets are not empty.  

\medskip

The  main purpose of this article is to define several types of filters on semigroups whose properties are related to  semigroup actions. For instance, we give several  examples and counterexamples of filters on $\N$ that possess one of the properties $H$'s but lack another of these properties with respect to the addition of the natural numbers. It is customary to use some algebraic properties of the semigroups to define dynamical properties of certain points of the phase space of a semigroup action. Two of these properties are thickness and syndeticity which  motivated us to build  left (right )thick filters and left (right) syndetic filters on the semigroup $(\N,+)$. It is know that some recurrence like properties of semigroup actions  use spacial families of subsets of the semigroup.  In the last section, we 
specifically use special filters to study some particular recurrence like properties and give some specific semigroup actions as examples and counterexamples.
At the end of the paper, we introduce the notion of $s$-periodic point where the letter ''$s$" is referred to syndeticity.

\section{Preliminaries}

The set of natural numbers will be denoted by the symbol $\mathbb{N}$ and the set of prime numbers by  $\mathbb{P}$, The set of all subsets of a set $X$ will be denoted by $\mathcal{P}(X)$. Given an infinite set $X$, the symbol $[X]^{< \omega}$ will stand for the finite subsets of $X$. The {\it Fr\'echet filter}  on an infinite set $X$ is the filter $\mathcal{F}_r:=\{ A \subseteq X : |X \setminus A| < \omega\}$. In the case that we need to specify the set $X$ we shall use the symbol $\cf_r(X)$. A filter $\mathcal{F}$ on $X$ is called {\it free} if $\mathcal{F}_r \subseteq \mathcal{F}$ (equivalently, $\cap\cf = \emptyset$) and it is called {\it fixed} if $\cap\cf \neq \emptyset$. For every filter $\cf$ we define $\cf^+ = \{ E \subseteq S : \forall F \in \cf \big( E \cap F \neq \emptyset \big)\}$.  The filter generated by  a family $\mathcal{A}$ with the infinite intersection property will be denoted by 
 $\langle \mathcal{A} \rangle = \{ F \subseteq X : \exists A_0,\ldots, A_n \in \mathcal{A}\big(\bigcap_{i \leq n}A_i \subseteq F\big) \}$.
 For an infinite set $X$, a family $\mathcal{B} \subseteq \mathcal{P}(X)$ is called a filter base if: 
\begin{enumerate}
\item  $\emptyset \notin \mathcal{B} \neq \emptyset$; 

\item  $\mathcal{F}_r \subseteq  \mathcal{B}$ and

\item  if $B_1, B_2 \in \mathcal{B}$, then there is $B_3 \in \mathcal{B}$ such that $B_3 \subseteq B_1 \cap B_2$.
\end{enumerate}
  A filter base $\mathcal{B}$ is called a base for a filter $\mathcal{F} $ if $ \cf = \langle \mathcal{B} \rangle$.  
  
 \medskip
 
We recall that a semigroup is a set $S$ with an associative operation $\circ: S \times S \to S$. Just in case, to specify the operation of a semigroup we shall use the notation $(S,\circ)$.    Given a semigroup $S$, for every $s \in S$ and for every $A \subseteq S$, we set
$s^{-1}A = \{ t \in S : st \in A\}$ and $As^{-1} = \{ t \in S : ts \in A\}$. Observe that $ss^{-1}A \subseteq A$ and $As^{-1}s \subseteq A$,
for all $s \in S$ and  $A \subseteq S$. In a more general setting, for $D \in [S]^{<\omega}$ and $A \subseteq S$ we set $D^{-1}A = \bigcap_{s \in D}s^{-1}A$ 
and $AD^{-1} = \bigcap_{s \in D}As^{-1}$.

\medskip

 For the reader's convenience, we recall the definitions of a semigroup action and of $\omega$-limit set.

\begin{defi} Let $X$ be a metric compact space and let $S$ be a semigroup. A function $\mu: S \times X \to X$ is an {\it action} if
\begin{enumerate}
 \item  $\mu(s,\mu(t,x)) = \mu(st,x)$ for all $x \in X$ and $s,t \in S$;

 \item  the function $\mu_s: X \to X$ defined by $x \mapsto \mu(s,x)$ is continuous for all $s \in S$; and

\item  if $S$ has an identity element $e$, then $\mu(e,x) = x$ for all $x \in X$. 
\end{enumerate}
\end{defi}

 In some cases, we will simply write $sx$  instead  of $\mu_s(x)$ for each $s \in S$ and $x \in X$. For $Y \subseteq X$ and $F \subseteq S$, we put $FY := \{ sy: s \in F \ \text{and} \ y \in Y\}$ and  $F^*Y :=\{ x \in X : 
\exists s \in F \exists y\in Y( sx = y) \}$. 

\begin{defi}\label{defiomega} Let $\mu: S \times X \to X$ be an action and $\emptyset \neq \mathcal{B} \subseteq \mathcal{P}(S)$. The $\omega$-limit set of $Y \subseteq X$ with respect to $\mathcal{B}$ is the set
$$
\omega_\mu(Y,\mathcal{B}) := \bigcap_{B \in \mathcal{B}} \overline{BY}
$$
and the  $\omega^*$-limit set of $Y \subseteq X$ is
$$
\omega^*_\mu(Y,\mathcal{B}) := \bigcap_{B \in \mathcal{B}} \overline{B^*Y}.
$$
For $x \in X$, we simply write $\omega_\mu(x,\mathcal{B})$ instead of $\omega_\mu(\{x\},\mathcal{B})$.  The $\omega$-limit set of  $x \in X$ is $\omega_\mu(x) := 
\omega_\mu(x,\cf_r)$.
\end{defi}

\medskip

The $\omega$-limit set defined by a family of subsets satisfying one of the $H$'s properties from above has the corresponding 
dynamical property according to the next lemma taken from  the article \cite{bs}.

\begin{lema}\label{omegasets} Let $\mu: S \times X \to X$ be an action and $\emptyset \neq \mathcal{B} \subseteq \mathcal{P}(S)$\footnote{Recall that $Y \subseteq X$ is {\it invariant} if $SY \subseteq Y$, and $Y$ is called {\it backward  invariant} if $S^*Y \subseteq Y$.}.
\begin{enumerate}
\item If  $\cf$ satisfies $H_1$, then $\omega_\mu(Y,\mathcal{B})$ is nonempty and invariant for every $\emptyset \neq Y \subseteq X$.

\item If  $\cf$ satisfies $H_3$, then $\omega^*_\mu(Y,\mathcal{B})$ is nonempty and invariant for every $\emptyset \neq Y \subseteq X$.

\item If $\mu_s$ is an open map for every $s \in S$ and $\cf$ satisfies $H_2$, then  $\omega^*_\mu(Y,\mathcal{B})$ is nonempty and backward invariant for every $\emptyset \neq Y \subseteq X$.

\item If $\mu_s$ is an open map for every $s \in S$ and $\cf$ satisfies $H_4$, then  $\omega_\mu(Y,\mathcal{B})$ is nonempty and backward invariant for every $\emptyset \neq Y \subseteq X$.
\end{enumerate}
\end{lema}

  E. Akin, in his book \cite[p. 33]{at}, listed some  notions of invariant translations:

\medskip

For a family  $\emptyset \neq \mathcal{F} \subseteq \mathcal{P}(S)$, we have the following properties:
\begin{enumerate} 
\item  $\cf$ is {\it  (-)-invariant} if  for every  $F\in \cf$ and  $s\in S$ we have that $s^{-1}F \in \cf$.

\item   $\cf$ is {\it  (+)-invariant} if for every  $F\in \cf$ and  $s\in S$ we have that $Fs \in \cf$. 

\item  $\cf$ is {\it invariant} if $\cf$ is both  (-)-invariant and  (+)-invariant  (\cite[Prop. 2.4]{at} ).
\end{enumerate}

\smallskip

The reader can easily verify that  that properties $H_1$ and $H_3$ coincide with the properties (-)-invariant and (+)-invariant, respectively, when the family  $\cf$ is a filter. We also have analogous statements for $H_2$ and $H_4$ properties:

\begin{lema}\label{masmenos} Let $S$ be a semigroup and $\mathcal{F}$ be a filter on $S$. 
\begin{enumerate} 
\item $\cf$ has property $H_1$ if and only  $\cf$ is  (-)-invariant.

\item $\cf$ has property $H_3$ if and only $\cf$ is  (+)-invariant. 

\item $\cf$ has property $H_2$ if and only $F\in \cf$ and  $s\in S$, then  $Fs^{-1} \in \cf$.

\item $\cf$ has property $H_4$ if and only $F\in \cf$ and  $s\in S$, then  $sF \in \cf$.
\end{enumerate}
\end{lema}

In the  paper  \cite[Exam. 2.2.1]{tse}, a filter $\cf$ on a semigroup is called {\it invariant} if $Fs^{-1} \in \cf$ for every $F \in \cf$ and $s \in S$ which means that the filter $\cf$ has property $H_2$.

\medskip

Next, we shall  justify why we shall only consider free filters. 

\begin{propo} Let $\mathcal F$ be a fixed filter of $\N$ such that $A:= \bigcap\cf \neq \emptyset$ and consider the semigroup $(\N,+)$.
\begin{enumerate}
 \item If $\mathcal F$ satisfies the condition $H_1$, then  there is $a\in\mathbb N$ such that 
$(a,+\infty) \subseteq F$ for all $F \in \cf$.

\item  $\mathcal F$ does not satisfy the condition $H_3$ (nor $H_4$). 
\end{enumerate}
\end{propo}

\proof  Suppose $\mathcal F$ satisfies $H_1$ (hence, $H_2$ as well). Let $a := \min\{A\}$ and fix $F \in \cf$.  Then, by Lemma \ref{masmenos}(1), we have that  $A  \subseteq F -n$  for every $n \in \N$ and hence $a+n \in F$ for every $n \in \N$. That is, $(a,+\infty) \subseteq F$ for all $F \in \cf$. Hence, we deduce that 
$\mathcal F$ does not satisfy the condition $H_3$ (nor $H_4$) since $(a,+\infty) \not \subseteq F +s$ for sufficient large $s \in \N$.
\endproof

Thus,  based on the previous  proposition, our filters that we shall consider in this paper will be free. 

\section{Semigroups and filters}

Our priority in this section is to define several types of filters with certain algebraic properties on the semigroup $(\N,+)$.  
Complementarily, we give examples of filters in the next standard semigroups.

\medskip

\begin{enumerate}
\item  ({\it Left zero semigroup})  $\circ_\ell: S \times S \to S$ given by $s \circ_\ell t = s$ for every $(s,t) \in S\times S$; 

\item  ({\it Right zero semigroup}) $\circ_r: S \times S \to S$ given by $ s \circ_r t = t$ for every $(s,t) \in S\times S$; 

\item  $\vee: \N \times \N \to \N$ given by $m \vee n = \max\{m,n\}$ for every $(m,n) \in \N\times \N$;  

\item  $\wedge: \N \times \N \to \N$ given by $m \wedge n = \min\{m,n\}$ for every $(m,n) \in \N\times \N$; and

\item  $S_\omega = \{ \sigma: \N \to \N \ | \ \sigma \ \text{ is bijective} \  \}$ with the composition of functions as group operation.
\end{enumerate}

\medskip

In the next lemma, we give another semigroup operation on $\N$ base on the definition given in clause $(4)$.

\begin{lema} Let $\varphi: \N \to \N$ be an increasing function such that $\varphi(\varphi(n)) = \varphi(n)$ for all $n \in\N$. Then the operation $\vee_\varphi:\N \to \N$
defined by 
$$
m \vee_\varphi n = \varphi(m) \vee \varphi(n) \ \text{for each}  \ (m,n) \in \N\times \N
$$
is associative. Thus, we have that $(S,\vee_\varphi)$ is a semigroup.
\end{lema}

\proof Let $m, n, k \in \N$. To carry out the proof we need to consider three cases.

\smallskip

Case I. $k \leq n$ and $m \leq n$.  It then follows that  
$$
(m \vee_\varphi n) \vee_\varphi k = \varphi\big (\varphi(m) \vee \varphi(n)\big) \vee \varphi(k) =  \varphi\big (\varphi(n)\big) \vee \varphi(k) =   \varphi(n) =  
$$
$$
 \varphi(m) \vee \varphi(n) = \varphi(m) \vee \varphi\big (\varphi(n)\big)   = \varphi(m) \vee \varphi\big (\varphi(n) \vee \varphi(k)\big) = m \vee_\varphi (n \vee_\varphi k).  
$$

\smallskip

Case II. $n \leq k$ and $m \leq k$.  So, we obtain that   
$$
(m \vee_\varphi n) \vee_\varphi k = \varphi\big (\varphi(m) \vee \varphi(n)\big) \vee \varphi(k)  =   \varphi(k) =  
$$
$$
 \varphi(m) \vee \varphi(k) = \varphi(m) \vee \varphi\big (\varphi(k)\big)   = \varphi(m) \vee \varphi\big (\varphi(n) \vee \varphi(k)\big) = m \vee_\varphi (n \vee_\varphi k).  
$$

\smallskip

Case III. $n \leq m$ and $k \leq m$.  So, we obtain that   
$$
(m \vee_\varphi n) \vee_\varphi k = \varphi\big (\varphi(m) \vee \varphi(n)\big) \vee \varphi(k) =  \varphi\big (\varphi(m)\big) \vee \varphi(k) =   \varphi(m) =  
$$
$$
   \varphi(m) \vee \big (\varphi(n) \vee \varphi(k)\big) =  \varphi(m) \vee \varphi\big (\varphi(n) \vee \varphi(k)\big) = m \vee_\varphi (n \vee_\varphi k).  
$$
\endproof

It is easy to find an example of a strictly increasing function $\varphi: \N \to \N$ for which the operation $\vee_\varphi: \N \times \N \to \N$ is not associative. We give next an elementary technique to find many functions $\varphi: \N \to \N$ that satisfy the condition of the previous lemma.

\begin{ejem} Let $(a_n)_{n \in \N}$ be a strictly  increasing sequence on $\N$ such that $a_0 = 0$. We define $\varphi: \N \to \N$ by
$\varphi(0) = 0$ and $\varphi(i) = a_n$ whenever $i \in (a_{n-1},a_n]$ for every $1 \leq n \in \N$. It is evident that $\varphi$ is increasing and, for every $i \in \N$, we have that  $\varphi\big(\varphi(i)\big) = \varphi\big(a_n\big) = a_n = \varphi(i)$ provided that $i \in (a_{n-1},a_n]$.
\end{ejem}

The next example of a semigroup is a trivial generalization of the rectangular band semigroup on $\N^2$:

\medskip

Let $1 < k \in \N$, $1\leq r< k$ and $i_1, \ldots, i_r$ with $i_1< \ldots < i_r$.   Then, we define $\star_{k,r}:  \N^k \times \N^k \to \N^k$ by 
$$(m_1,\ldots,m_k) \star_{k,r} (n_1,\ldots,n_k) = (m_1,\ldots, m_{i_1-1},n_{i_1}, m_{i_1+1}, \ldots m_{i_r-1},n_{i_r},m_{i_{r+1}},\ldots,m_k)
$$ 
for each $(m_1,\ldots,m_k), (n_1,\ldots,n_k) \in \N^k$. To be more precise, we replace $m_{i_1}, \ldots, m_{i_r}$ by $n_{i_1}, \ldots, n_{i_r}$  keeping the corresponding indexed places. Let us convince the reader that the operation $\star_{k,r}$ is associative:
Indeed, for every $(m_1,\ldots,m_k),$  $(n_1,\ldots,n_k), (\ell_1,\ldots,\ell_k) \in \N^k$ we have that
$$
\big[(m_1,\ldots,m_k) \star_{k,r} (n_1,\ldots,n_k)\big]  \star_{k,r} (\ell_1,\ldots,\ell_k) = 
$$
$$
 (m_1,\ldots, m_{i_1-1},n_{i_1}, m_{i_1+1},\ldots m_{i_r-1},n_{i_r},m_{i_{r+1}},\ldots,m_k)  \star_{k,r} (\ell_1,\ldots,\ell_k)
$$
$$
=  (m_1,\ldots, m_{i_1-1},\ell_{i_1}, m_{i_1+1},\ldots, m_{i_r-1},\ell_{i_r},m_{i_{r+1}},\ldots,m_k)
$$
and
$$
(m_1,\ldots,m_k) \star_{k,r} \big[(n_1,\ldots,n_k) \star_{k,r} (\ell_1,\ldots,\ell_k) \big] = 
$$
$$
(m_1,\ldots,m_{k}) \star_{k,r}(n_1,\ldots, n_{i_{1}-1}\ell_{i_1}, n_{i_1+1}, \ldots,n_{i_r-1},\ell_{i_r},n_{i_{r+1}},\ldots,n_k) 
$$
$$
=  (m_1,\ldots, m_{i_1-1},\ell_{i_1}, m_{i_1+1}, \ldots, m_{i_r-1},\ell_{i_r},m_{i_{r+1}},\ldots,m_k).
$$
Thus, we have that $(\N^k,\star_{k,r})$ is a semigroup for every $1 \leq r < k \in \N$. The standard regular band semigroup operation $\star_{k,r}$ is when  $i_1 = r+1,\ldots, i_{r} = k$. In what follows,  the symbol  $\star_{k,r}$ will denote the regular band semigroup operation  on $\N^k$.   The indexes $i_1, \ldots, i_r$ will be specified when is needed. 

\medskip

The reader should observe that  in all operations on $\N$ given  at the beginning of the section, the Fr\'echet filter $\mathcal{F}_r$ on $\N$ has the property $H_1$. Next, we give a condition that guarantees the property $H_1$ (or $H_2$) for the Fr\'echet filter.
 
 \medskip
 
 Let us recall that  a semigroup $S$ is {\it left cancelable} (respect., {\it right cancelable}) if $st = sr$ (respect., $ts = rs$), then $t = r$ for every $r, s, t \in S$.
 
\begin{lema} If the semigroup $S$ is left cancelable (resp.. right cancelable), then the Fr\'echet filter $\mathcal{F}_r$ has property $H_1$ (resp., $H_2$). 
\end{lema}

\proof Let $s \in S$ and $F = S \setminus A$ where $A \in [S]^{< \omega}$. Define  $B = S \setminus C$ where $C = \{ t \in S : st \in A\}$, notice that  $C$ is finite since $S$ is left cancelable. Assume that there is  $b \in B$ for which  $sb \notin F$.  So, $sb \in  A$ which implies that $b \in C$, but this is a contradiction.
Therefore, $sB \subseteq F$.
\endproof

Next, let us analyze whether or not certain filters has one of the properties listed in Definition \ref{hproperty} for some particular semigroups.
 
\begin{ejem}\label{filterh} 
$(1)$ In the semigroup $(\N^k,+)$, the Fr\'echet filter $\cf_r(\N^k)$ satisfies properties $H_1$, $H_2$, $H_3$ and $H_4$, for every $1 \leq k \in \N$.

$(2)$ In the  left zero semigroup  $(S,\circ_\ell)$, all filters satisfy properties $H_2$ and $H_3$ and no one of them 
 satisfies $H_1$ and $H_4$.  

$(3)$ In the right zero semigroup $(S,\circ_r)$, all filters satisfy properties $H_1$ and $H_4$ and no one of them 
 satisfies $H_2$ and $H_3$. 

$(4)$ In the semigroup $(\N,\vee)$, every filter satisfies properties $H_1$, $H_2$, $H_3$ and $H_4$. 

$(5)$ In the semigroup $(\N,\wedge)$, no filter satisfies properties $H_1$, $H_2$, $H_3$ and $H_4$.

$(6)$ In the rectangular band semigroup $(\N^2,\star_{2,1})$, the Fr\'echet filter $\cf_r(\N^2)$ has only properties $H_1$ and $H_2$.

$(7)$ Let $\varphi:\N \to \N$ be a strictly increasing function such that $\varphi\big(\varphi(n)\big) = \varphi(n)$ for all $n \in \N$ and $\cf$ be a filter on $\N$.
Consider the  semigroup $(\N,\vee_\varphi)$. If $F \cap \varphi(\N) = \emptyset$ for some $F \in \cf$, then $\cf$ has not neither  property $H_1$ nor property $H_3$.
However, for every filter $\cf$ on $\N$, we have that the filter\footnote{Here, $\varphi(\cf) := \{ E \subseteq \N : \varphi^{-1}(E) \in \cf\}$ is a filter on $\N$.} $\varphi(\cf)$ has properties  $H_1$ and $H_3$.
\end{ejem}

\proof
$(1)$. This is evident. 

$(2)$. Since $F  \circ_\ell s= F$ and $s  \circ_\ell F = \{s\}$ for all $ F \in [S]^\omega$ and $s \in S$, we deduce that
each filter satisfies properties $H_2$ and $H_3$ and does not satisfy  $H_1$ nor $H_4$.  

\medskip

$(3)$.  As $s  \circ_r F = F$ and $F  \circ_r s = \{s\}$ for all $ F \in [S]^\omega$ and $s \in S$, we obtain that
every filter satisfies properties $H_1$ and $H_4$ and does not satisfy  $H_2$ nor $H_3$.  

\medskip

$(4)$. Consider the semigroup $(\N,\vee)$ and let $\cf$ be an arbitrary filter on $\N$. Then, for every $F \in \cf$ and $s \in \N$, we have that 
$\big(F \setminus \{0,\ldots, s\}\big)  \vee s  \subseteq F$.  Hence, every filter satisfies $H_1$ and $H_2$. And since
$F \setminus \{0,\ldots, s\} \subseteq F \vee s = \big(F \setminus \{0,\ldots, s\}\big)  \cup \{s\}$  and $F \setminus \{0,\ldots, s\} \in \cf$ for every $F \in \cf$ and $s \in \N$, we must have that $\cf$ satisfies $H_3$ and $H_4$.

\medskip

$(5)$.  Now, let us analyze the semigroup $(\N,\wedge)$. First of all, observe that $F \wedge s = \big(F \cap \{0,\ldots,s-1\}\big) \cup \{s\}$
for every $F \in [\N]^\omega$ and $s \in \N$. Hence, it is evident that no filter satisfies $H_3$ and $H_4$. Given a filter $\cf$ on $\N$, if $s \in \N$, then we have that $\N \setminus \{s\} \in \cf$ and $E \wedge s  \not \subseteq \N \setminus \{s\}$ for every $E \in [\N]^\omega$. So, $\cf$ cannot have properties $H_1$ and $H_2$.

\medskip

$(6)$. It is time to consider the rectangular band semigroup $(\N^2,\star_{2,1})$. Recall that  $\cf_r(\N^2) = \{ F \subseteq \N^2 : | \N^2 \setminus F| < \omega \}$.  For each $(m,n) \in \N^2$, we define $V(m) = \{m\} \times\N$ and $H(n) = \N \times\{n\}$.  For $E \in [\N^2]^\omega$ and $(m_1,n_1) \in \N^2$, we know that  $E \star_{2,1} (m_1,n_1) \subseteq H(n_1)$ and  $(m_1,n_1) \star_{2,1} E \subseteq V(m_1)$, and hence we deduce that
 $\cf_r(\N^2)$ cannot have neither $H_3$ nor $H_4$. Assume that $F = \N^2 \setminus A$ where $A \in [\N]^{< \omega}$. Then for every $(m_1,n_1) \in \N^2$, we have that  $E \star_{2,1} (m_1,n_1) \subseteq F$ where $E := \{ (m,n) : m \notin \bigcup_{(a,b) \in A}  (V(n_1) \cap H(a)) \} \in \cf_r(\N^2)$, and $(m_1,n_1) \star_{2,1} G \subseteq F$ where $G := \{ (m,n) :n \notin \bigcup_{(a,b) \in A}  \big(V(b) \cap H(m_1)\big) \} \in \cf_r(\N^2)$. So,  $\cf_r(\N^2)$ has $H_1$ and $H_2$. 
 
 \medskip
 
 $(7)$ It is know that $m \vee_\varphi n \in \varphi(\N)$ for all $m, n \in \N$. Hence, if $F \cap \varphi(N) = \emptyset$ for some $F \in \cf$, then $s \vee_\varphi E \not \subseteq F$ for all  $E \in \cf$ and hence we conclude that  $\cf$ cannot have neither  property $H_1$ nor  property $H_3$.
 Now, fix a  filter $\cf$ on $\N$. Observe that  $\varphi(\N) \in \varphi(\cf)$ and $\varphi(m) = m$ for all $m \in \varphi(\N)$. Hence, $s \vee_\varphi \big(F \cap \varphi(\N \setminus \{0,\ldots,s\})\big) \subseteq \varphi(F)$ for every $s \in \N$ and for every $F\in \cf$. Hence, we deduce that $\varphi(\cf)$ has properties  $H_1$ and $H_3$.
 \endproof

As we know, several actions by the semigroup $(\N,+)$ came out from a continuous function $f:X \to X$, where $X$ is a compact metric space (discrete dynamical systems). This is the reason why we will address our analysis to some properties of the semigroup $(\N,+)$  in relation to some filters on $\N$.
Let us write some suitable statements equivalent to the $H$'s properties with respect to the semigroup $(\N,+)$.

\begin{lema}\label{hss} Let $\mathcal F \subseteq \mathcal{P}(\N)$.
\noindent 

$(1)$ The following conditions are equivalent:
\begin{enumerate}
\item[$\bullet$]  $\mathcal F$ satisfies property $H_1$ ($H_2$) with respect to the semigroup $(\N,+)$.
\item[$\bullet$]  For each $F\in\mathcal F$, there exists  $\{F_n : n\in\mathbb N\} \subseteq \mathcal F$ such that $F=F_1$ and $F_{n+1}+1\subseteq F_n$ for all $n \in \N$.

\item[$\bullet$]  For each  $F\in\mathcal F$, there exists $\{ F_n : n\in\mathbb N\} \subseteq \mathcal F$ such that $F=F_1$ and 
$$
 \ldots\subseteq F_{n+1}+n\subseteq F_n+n-1\subseteq \ldots\subseteq F_3+2\subseteq F_2+1\subseteq F_1.
$$ 
\end{enumerate}
$(2)$ The following statements are equivalent.
\begin{enumerate}
\item[$\bullet$]  $\mathcal F$ satisfies property $H_3$ ($H_4$) with respect to the semigroup $(\N,+)$.
\item[$\bullet$]  For each $F\in\mathcal F$, there exists $\{F_n : n \in \N\} \subseteq \mathcal{F}$ such that $F=F_1$ and $F_{n+1}\subseteq F_n+1$ for all $n \in \N$.
\item[$\bullet$]  For each $F\in\mathcal F$, there exists  $\{ F_n : n \in \N\} \subseteq \mathcal{F}$ such that $F=F_1$ and 
$$
  F_{n+1}\subseteq F_n+1\subseteq \ldots\subseteq F_3+n-2\subseteq F_2+n-1\subset F_1+n.
$$ 
\end{enumerate}
\end{lema}

We observe from Lemma \ref{filterh}$(3)$ that every ultrafilter on $\N$  satisfies properties $H_1$, $H_2$, $H_3$ and $H_4$ with respect to the semigroup
 $(\N,\vee)$. On the other hand,  these properties $H$'s  are not satisfied by any ultrafilter on $\N$ with respect to the semigroup $(\N,+)$ as we shall evidently see in the next theorem.
 
\begin{teo}\label{ultra} Each ultrafilter on $\N$ does not satisfies any properties $H_1$, $H_2$, $H_3$ and $H_4$ with respect to the semigroup $(\N,+)$.
\end{teo}

\proof  Let $p$ be an ultrafilter on $\N$. First, suppose that  $2\N \in p$. Then it is impossible to find $E \in p$ such that $E + 1 \subseteq 2\N$ since $\big(E \cap 2\N\big) +1$ consists of odd numbers.  If there would be $F\in p$ so that $F \subseteq 2\N +1$, then  $F \cap 2\N \neq \emptyset$ consists of even numbers.
Two contradictions similar to the last ones are obtained in the case when $2\N +1 \in p$. Thus, $p$ cannot have properties  $H_1$, $H_2$, $H_3$ nor $H_2$. 
\endproof

The next result is a slight modification of Theorem 5.7 from \cite{hs} and we decide to include it since it is related to a Ramsey type statement.

\begin{lema}\label{hindman} For a filter base $\mathcal{B}$ on a semigroup $S$ and $s \in S$, consider the following assertions:
\begin{enumerate}
\item[I.]  If $S = \bigcup_{1 \leq i \leq n}P_i$, then there are  $B \in \mathcal{B}$ and $1 \leq j \leq n$ such that $sB \subseteq P_j$.

\item[II.] There is a filter $\cf$ such that for every   $F \in \mathcal{F}$ there is $B \in \mathcal{B}$ such that $sB \subseteq F$.
\end{enumerate}
Then, I implies II. Besides, if $p$ is an ultrafilter on $S$ satisfying  II with respect to the point $s$, then $S$ also satisfies I with respect to $s$. Hence, if $p$ is an ultrafilter on $S$ satisfies $H_1$, then $p$ also satisfies property I for all $s \in S$.
\end{lema}

\proof Assume that condition I is satisfied. $\mathcal{A} := \{ A \subseteq S: \forall B \in \mathcal{B}\big( sB \cap A \neq \emptyset \big) \}$. Let us see that $\mathcal{A}$ has the finite intersection property. Indeed, let $A_1,\ldots, A_n \in \mathcal{A}$ and assume that $\bigcap_{1 \leq i \leq n}A_i = \emptyset$. Then, $S = \bigcup_{1 \leq i \leq n}(S \setminus A_i)$ and so  there are $B \in \mathcal{B}$ and $0 \leq j \leq n$ such that $sB \subseteq S \setminus A_j$, but this is a contradiction. Thus, $\mathcal{A}$ has the finite intersection property. Hence, we  may consider the filter  $\mathcal{F}$ generated by $\mathcal{A}$. Fix any 
$F \in \mathcal{F}$. Then, $S \setminus F \notin \mathcal{A}$ and so there is $B \in \mathcal{B}$  so that  $sB \cap (S \setminus F) = \emptyset$ which implies that $sB \subseteq  F$. The last assertion involving an ultrafilter is evident.
\endproof

After making some easy changes to the previous lemma, the reader will realize that there is a version for property $H_2$ of such lemma. Property I tells us that there are some difficulties in finding ultrafilters on a semigroup with property $H_1$.  

\medskip

Concerning  Theorem \ref{ultra},  it is possible to generate  $\mathfrak{c}$-many countable generated filters (which are not ultrafilters) that do not satisfy any of the properties $H_1$, $H_2$, $H_3$ and $H_4$.

\begin{ejem}\label{filtrosnoh} There are $\mathfrak{c}$-many pairwise distinct filters whom do not satisfy any of the properties $H_1$, $H_2$, $H_3$ and $H_4$ with respect to the semigroup $(\N,+)$.  To find such filters, we fix a strictly increasing sequence of natural numbers $(s_n)_{n\in\mathbb N}$ such that $3 \leq s_0$ and $s_{n} \backslash s_{n+1}$ for every $n \in \N$. For each $n \in \N$, choose  $m_n \in\mathbb N$ so that   $s_{n+1}=m_ns_n $. Now, we  inductively proceed to define a set  $\{b^n_t : n \in \N \ \text{and}  \ t \in \{0,1\}^{n}\}$ as follows:
$$
b_\emptyset^0=0, \ b_{t^\frown 0}^{n+1}=b_t^{n}+0 \ \text{and} \ 
 b_{t^\frown1}^{n+1}=b_t^{n}+s_{n} \ \text{for every} \ n \in \N \ \text{and} \ t \in \{0,1\}^{<\omega} \ \text{with}  \ dom(t) = n.
$$
Observe that for every $n \in\mathbb N$ and for each  $t \in \{0,1\}^{n}$, it is fulfilled that
$$
s_0 \backslash b_t^n \  \text{and} \ s_{n+1}\mathbb N+b_{t^\frown i}^{n+1}\subseteq s_n\mathbb N+b_t^n.
$$
The condition $s_0 \backslash b_t^n$, for every $n \in \N$, can be easily established by induction. For $n = 0$ we have that 
$$s_{1}\mathbb N+b_{0}^{1}\subseteq s_0\mathbb N+b_\emptyset^0 = s_0\mathbb N \ \text{and} \
s_{1}\mathbb N+b_{1}^{1}\subseteq s_0\mathbb N+b_\emptyset^0 = s_0\mathbb N.
$$
For all $0 < n \in \N$  we have that  
 $$s_{n+1}\mathbb N+b_{t\frown i}^{n+1}= m_ns_n\mathbb N+b_t^n+is_n = (m_n +i)s_n\mathbb{N}+b_t^n \subseteq s_n\mathbb{N}+b_t^n$$
 for each $t \in \{0,1\}^n$ and $i \in \{0, 1\}$.  So, we obtain that for each  $\varphi \in\{0,1 \}^{\mathbb N}$ the family 
$\{ s_n\mathbb N+b_{\varphi\upharpoonright n} : n \in \N \}$ has the finite intersection property. Hence, we define $\cf_\varphi = \langle \{ s_n\mathbb N+b_{\varphi\upharpoonright n} : n \in \N \} \cup \cf_r\rangle$.
Next, observe that 
$$
s_{k}\mathbb N+b_{t^\frown i}^{k} +1 = m_{k-1}s_{k-1}\mathbb N+b_{t^\frown i}^{k} +1  \not \subseteq s_n\mathbb N+b_r^n,
$$
and 
$$
s_{k+1}\mathbb N+b_{t^\frown i}^{k+1} = m_ks_{k}\mathbb N+b_{t^\frown i}^{k+1} \not \subseteq s_n\mathbb N+b_r^n +1  
$$
for every $n \leq k \in \N$,  $t \in \{0,1\}^k$ and  $r \in \{0,1\}^n$.
 By Lemma \ref{hss}, we conclude that $\cf_\varphi$ does not have any of the properties $H_1$, $H_2$, $H_3$ and $H_4$.
Finally,  we remark from the definition that
$$
s_{n+1}\mathbb N+b_{t^\frown 0}^{n+1} =  s_{n+1}\mathbb N+b_t^n \ \text{and} \ s_{n+1}\mathbb N+b_{t^\frown 1}^{n+1} =  s_{n+1}\mathbb N+b_t^n + s_n,
$$
for every $n \in \N$ and $t \in \{0,1\}^n$. Hence, we must have that 
$$
\big(s_{n+1}\mathbb N+b_{t^\frown 0}^{n+1}\big) \cap \big( s_{n+1}\mathbb N+b_{t^\frown 1}^{n+1}\big) = \big(s_{n+1}\mathbb N+b_t^n\big)
 \cap \big(s_{n+1}\mathbb N+b_t^n + s_n\big) = \emptyset
$$
 for all $n \in \N$ and $t \in \{0,1\}^n$. It then follows that  $\cf_\varphi \neq \cf_\phi$ for distinct  $\varphi, \phi \in \{0, 1\}^\N$.
\end{ejem}

\medskip

Our next task is to construct filters on $\N$  satisfying property $H_1$ (and property $H_2$) and do not satisfying property $H_3$ (and property $H_4$) with respect to the semigroup $(\N,+)$. 

\begin{ejem}\label{h0}  We first consider a sequence $(d_n)_{n \in \N}$ of natural numbers such that $d_0 = 0$ and $d_n + n <  d_{n+1}$ for every $n \in \N$. For the construction we shall use the pairwise disjoint family of closed intervals $\{ [d_n,d_n+n] : n \in \N \}$ of $\N$. For every  $j \in \N$ we define 
$$
F_j := \bigcup_{1 \leq i \in \N}[d_{j+i},d_{j+i} + i]. 
$$
It is evident that the family $\{ F_j : j \in \N\}$ has the finite intersection property. Our  filter is  $\cf:= \langle \cf_r \cup \{ F_j : j \in \N\}\rangle$. To prove that $\cf$ has property and does not have property $H_3$ we need to prove the next assertions:
\begin{enumerate}
 \item  $d_n \in F_{j}$ for every $n, j \in \N$ with $j < n$; 
 
 \item  $F_{j+1} \subseteq F_j$ for every $j \in \N$; 
  
\item  $F_{i} + s \subseteq F_j$ whenever $s < i - j$ and $s, i, j \in \N$; and

\item  $F_{j} \not \subseteq F_s + s$ for every  $s, j \in \N$ with $1 \leq s$.
\end{enumerate} To prove the first clause, if $j < n$, then $d_n = d_{j + n-j} \in [d_{j + n-j}, d_{ j+ n-j} + n-j] \subseteq F_j$.  Now, for every $j \in \N$, we have that  
$$
F_{j+1} = \bigcup_{1 \leq i \in \N}[d_{j+1+i},d_{j+1+i} + i]\subseteq \bigcup_{1 \leq i \in \N}[d_{j+1+i},d_{j+1+i} + i + 1] \subseteq F_j. 
$$
To prove the  third assertion we observe that if $s <  i - j$. then  
$$
x \in F_i \Rightarrow \exists k \in \N\big(d_{i + k} \leq x \leq d_{i + k} + k \big) \Rightarrow d_{j +(i - j) + k}  \leq x + s \leq d_{j +(i - j) + k}  + k + s
$$
$$
\leq d_{j +(i - j) + k}  + (i-j) + k \Rightarrow x \in F_j. 
$$
This shows that $F_{i} + s \subseteq F_j$ whenever $s < i - j$.  The forth assertion follows from the fact that  $d_{j + s} \notin F_s + s$. 

\medskip

We are ready to prove that the filter $\cf$ has property $H_1$. Indeed, fix $F \in \cf$ and $s \in \N$.  Without loss of generality, assume that $F = F_j$ for some $j \in \N$. If we choose  $i \in \N$ so that $s < i - j$, by the second listed assertion, then we obtain that  $F_i + s \subseteq F_j = F$.  By clause $(4)$, we conclude that $\cf$ does not satisfy $H_3$.
\end{ejem}

By using the method  of the  previous example, we shall construct $\mathfrak{c}$-many filters on the semigroup $(\N,+)$ having property $H_1$ (and property $H_2$) and they do not satisfy property $H_3$ (nor $H_4$): 

\begin{ejem}\label{h1}  For the construction we shall consider the family of closed intervals $\{ [2^{2n+\varepsilon},2^{2n+\varepsilon}+n] : n \in \N \ \text{and } \varepsilon \in \{0, 1\}\}$ of $\N$. For every $\varphi: \N \to \{0, 1\}$ and $j \in \N$ we define 
$$
F_\varphi^j := \bigcup_{j < n}[2^{2n+\varphi(n)},2^{2n+\varphi(n)}+n-j]. 
$$
Now, for every $\varphi \in \{0, 1\}^{\N}$, we define the filter  $\cf_{\varphi} := \langle \cf_r \cup \{ F^j_\varphi : j \in \N\}\rangle$.  In virtue of  Example \ref{h0}, we know that $\cf_\varphi$ has property $H_1$ (and hence $H_2$ as well) for each  $\varphi \in 2^{\N}$.
Finally, suppose that $\rho, \phi \in \{0, 1\}^\N $ are distinct. Fix $k \in \N$ for which, without loss of generality, $ \rho(k) =0$ and $\phi(k) = 1$.
Then,  we have that $[2^{2k+\rho(k)},2^{2k+\rho(k)}+k-(k-1)] = [2^{2k},2^{2k}+1] \subseteq F_\rho^{k-1}$.  On the other hand, we have that  
$\emptyset = [2^{2k+1},2^{2k+1}+1] \cap F_\phi^j$ for all $j \in \N$. So, $F_\rho^{k-1} \in \cf_\rho \setminus \cf_\phi$. Therefore, $\cf_\rho \neq \cf_\phi$.
\end{ejem}

Now, we will construct $\mathfrak{c}$-many filters on the semigroup $(\N,+)$ having property $H_3$ (and property $H_4$) and they do not satisfy property $H_1$ (nor $H_2$): 

\begin{ejem}\label{h3}  By proceeding in a way similar to the previous example, for every $\varphi \in \{0, 1\}^{\N}$ and $j \in \N$ we define 
$$
E_\varphi^j := \bigcup_{j < n}[2^{2n+\varphi(n)}-n +j,2^{2n+\varphi(n)}]. 
$$
Now, for every $\varphi \in \{0, 1\}^{\N}$ we define the filter  $\mathcal{E}_{\varphi} := \langle \cf_r \cup \{ E^j_\varphi : j \in \N\}\rangle$. Fix $\varphi \in 2^{\N}$. To see that $\mathcal{E}_\varphi$ has property $H_3$ and does not have property $H_3$ as well,  we notice that each $\varphi \in \{0, 1\}^{\N}$ satisfies the following:
\begin{enumerate}
 \item  $E_\varphi^i + 1 \not \subseteq E_\varphi^0 = \bigcup_{0 < n}[2^{2n+\varphi(n)}-n,2^{2n+\varphi(n)}]$ for every $i \in \N$;
 
 \item  $E_\varphi^{i} \subseteq  E_\varphi^j$ for every $i, j \in \N$ with $j < i$; and

\item  $E^0_\varphi \cap [2^{2i + \varphi(i)},\infty) \subseteq E_\varphi^{j} + s = \bigcup_{j < n}[2^{2n+\varphi(n)}- n +j+s,2^{2n+\varphi(n)}+s]$ for every $s, j \in \N$ with $j+s < i$.
\end{enumerate}
 By using an argument similar to the one use in the previous example we can established that  $\mathcal{E}_\rho \neq \mathcal{E}_\phi$ whenever $\rho \neq \phi$ and $\rho, \phi \in \{0, 1\}^{\N}$.
\end{ejem} 

In discrete dynamical systems, special filters on $\N$ are used to find points in the phase space having some interesting  dynamical properties. Examples are given in the  books \cite{at} and \cite{fu} and papers \cite{Bla} and \cite{GarciaFerreira2012a}. Particularly, in the book \cite{at}, the author introduced the notion of  thick  filter: A filter $\cf$ on a semigroup $S$ is {\it thick} is for each $F \in \cf$ and for every $s_1,\ldots, s_n \in S$ we have that $\bigcap_{1\leq i \leq n}Fs_i^{-1} \in \cf$.  But, this definition of thick filter is equivalent to having property $H_2$, because of  clause $(3)$ of Theorem \ref{masmenos}. There is a standard notion of thick subset\footnote{$A \subseteq \N$ is {\it thick} if for every $n \in $ there is $a \in A$ such that $a+i \in A$ for each $i \leq n$} of  the semigroup $(\N,+)$ that  can be generalized to provide  some  variations  of thickness:

\begin{defi} Let $S$ be a semigroup, $A \subseteq S$ and $\cf$ be a filter on $S$.
\begin{enumerate}
\item $A$ is {\it left thick} if for every $D \in [S]^{<\omega}$ we have that $AD^{-1} \neq \emptyset$.

\item $A$  is {\it right thick} if for every $D \in [S]^{<\omega}$ we have that $D^{-1}A \neq \emptyset$.

\item $A$  is {\it thick} if for every $D \in [S]^{<\omega}$ we have that $AD^{-1} \neq \emptyset \neq D^{-1}A$.

\item $\cf$ is a {\it left thick filter} if every element of $\cf$ is a left thick set. 

\item $\cf$ is a {\it right thick filter} if every element of $\cf$ is a right thick set. 

\item $\cf$ is a {\it thick filter} if it is both a left thick filter and a right thick filter. 
\end{enumerate}
\end{defi}

According to the  comment right before the previous definition, every filter with property $H_1$ is right thick, and every  filter with property $H_2$
is left thick. In the next example, we give a filter $\cf$ that is a thick filter without property $H_1$.  It is worthy to remark that the Fr\'echet filter $\cf_r(\N)$ fails to be right thick in the semigroup $(\N,\circ_l)$ and it is not left thick in the semigroup $(\N,\circ_r)$.

\begin{ejem} Consider the semigroup $(\N,+)$. For every $j \in \N$, we set $G_j := \bigcup_{j < n}[4^n,4^n+n] \cup \{ 4^n + 2^n : j < n \in \N\}$. Fix $j \in \N$ and $\{s_1,\ldots, s_k\} \subseteq \N$. Choose $\ell \in \N$ so that $\max\{j, s_1,\ldots, s_k\} < \ell$ and observe that
$4^\ell \in \bigcap_{i \leq k}s_i^{-1}G_j$ since $s_i  + 4^\ell \in [4^\ell,4^\ell+\ell]$ for each $i \leq k$.  This shows that $G_j$ is thick. 
Thus, we obtain that the filter $\mathcal{G}:= \langle \cf_r \cup \{ G_j : j \in \N\}\rangle$ is  thick. On the other side, observe that $1+G_i \not \subseteq G_j$ since $4^n + 2^n + 1 \notin G_j$ provided that  $i, j \in \N$ and $\max\{i,j\} < n \in \N$.
So,   $\mathcal{G}$  does not have property $H_1$. 
\end{ejem}

It is worthy to mention that if $\cf$ is a right thick filter, then $|\bigcap_{1\leq i \leq n}s_i^{-1}A| = \omega$ for every $s_1,\ldots, s_n \in S$ and $F \in F$ since our filters contain the Fr\'echet filter. The same assertion holds for left thick filters. Hence, we observe  that  in the left zero semigroup $(S,\circ_\ell)$ there are not left thick filters. Indeed, if $s_1,\ldots, s_n \in S$, then $S \setminus \{s_1,\ldots, s_n\} \in \cf$ and $\bigcap_{1\leq i \leq n}\big(S \setminus \{s_1,\ldots, s_n\}\big)s_i^{-1} = \emptyset$.

\medskip

There is another standard notion inside of the combinatorics of $(\N,+)$ which is named syndeticity. This notion may be rewritten and generalized  in several versions as follows.

\begin{defi} Let $S$ be a semigroup and $A \subseteq S$.
\begin{enumerate}
\item  $A$ is called {\it left syndetic} if there are  $s_i,\ldots, s_n \in S$ such that $S = \bigcup_{1\leq i\leq n}As_i^{-1}$. 

\item  $A$ is called {\it right syndetic} if there are  $s_i,\ldots, s_n \in S$ such that $S = \bigcup_{1\leq i\leq n}s_i^{-1}A$. 

\item  $A$ is called {\it syndetic} if it is both left syndetic and right syndetic. 

\item  A filter $\cf$ on $S$ is named {\it left syndetic} (resp., {\it right syndetic}) if it has a base consisting of left syndetic (resp.,  right syndetic) subsets of $S$. 

\item  A filter $\cf$ on $S$ is named {\it  syndetic} if it is both left syndetic and right syndetic. 
\end{enumerate}
\end{defi}

The following proposition is well-know for subsets of $N$.

\begin{propo} Let $S$ be a semigroup and $A \subseteq S$. Then, $A$ is left thick (resp., right thick) if and only if  $S \setminus A$ is not left syndetic (resp., right syndetic).
\end{propo}

\proof We only give a proof for left syndeticity. Assume that $A$ is left thick and $s_i,\ldots, s_n \in S$ satisfy that 
$S = \bigcup_{1\leq i\leq n}(S \setminus A)s_i^{-1}$. Then, we have that $\emptyset= \bigcap_{1\leq i\leq n}\big(S \setminus (S \setminus A)s_i^{-1}\big) = \bigcap_{1\leq i\leq n} As_i^{-1}$ which is impossible. Therefore, $S \setminus A$ is not left syndetic. 
 
 \smallskip
 
 Conversely, suppose that $\bigcap_{1\leq i\leq n}As_i^{-1} = \emptyset$ for some $s_i,\ldots, s_n \in S$. Then, it is evident that
$S = \bigcup_{1\leq i\leq n}(S \setminus A)s_i^{-1}$, but this is a contradiction. Thus, we show that $A$ is left syndetic.
\endproof
 
 Let us consider the seimgroup $(\N,+)$. It is not difficult to see that  the intersection of two syndetic sets of $\N$ is not syndetic. However, if $A$ is a syndetic  and $D\in [\N]^{<\omega}$, then $A \cap (\N \setminus D)$ is syndetic. Indeed, set $d = \max\{D\}$ and assume that $\{s_1,\ldots s_\ell\} \subseteq \N$ satisfies that  $S= \bigcup_{1\leq i \leq \ell}s_i^{-1}A$. Let $n \in \N$ and choose $1\leq i \leq \ell$ for which $n+ d + s_i \in A$. Then, we have that  $n \in (s_i+d)^{-1}\big(A \cap (\N \setminus D)\big)$. Therefore, $S= \bigcup_{1\leq i \leq \ell}(s_i+d)^{-1}\big(A \cap (\N \setminus D)\big)$. This remark will help us to construct syndetic filters with some $H$'s properties as follows.
 
 \begin{ejem} Here, we list some examples of syndetic filters and non-syndetic filters on the semigroup $(\N,+)$. 
 Let us recall what we did in Example \ref{h0}: Let $(d_n)_{n \in \N}$ be a sequence of natural numbers  such that $d_0 = 0$ and $d_n + n <  d_{n+1}$ for every $n \in \N$.  For every  $j \in \N$ we define 
$$
F_j := \bigcup_{1 \leq i \in \N}[d_{j+i},d_{j+i} + i]. 
$$
\begin{enumerate}
\item[$\rm{I.}$]  Suppose that there is $1 \leq b \in \N$ such that $ d_{n+1} - (d_n + n) = b$ for every $n \in \N$. Fix $j \in \N$ and $x \in \N$. Suppose that 
$x \notin F_j$. Then there is $i \in \N$ such that $d_{j+i} + i < x < d_{j+i +1}$. Hence,  there is $0 < s < j+b$ such that $x + s = d_{j+i+1} \in F_j$. This proves that  $\N = \bigcup_{0 \leq s < j+b}s^{-1}F_j$.  Therefore,  $F_j$ is syndetic for all $j \in \N$. Thus, the filter $\langle \{ F_i : i \in \N \} \cup \cf_r\rangle$ is syndetic and satisfies property $H_1$ (and $H_2$). 

\item[$\rm{II.}$]  The general method described in the previous example do not always produce syndetic sets. Indeed, suppose that  the sequence $(d_n)_{n \in \N}$ is strictly increasing and  $ d_{n+1} - (d_n + n) \xrightarrow[n \to \infty]{} \infty$. Fix $j \in \N$ and
$\{s_1, \ldots, s_\ell \} \subseteq \N$ where $\ell \in \N$. Choose $i \in \N$ such that $d_{j+i} + j + i + 1 + s_1+ \ldots s_\ell < d_{j+i +1}$. Then, we hace that 
$d_{j+i} + j + i + 1 \notin \bigcup_{1 \leq k \leq \ell} s_k^{-1}F_j$ and so $F_j$ cannot be syndetic. Thus the filter $\langle \{ F_i : i \in \N \} \cup \cf_r\rangle$ is not syndetic and has property $H_1$.
\end{enumerate}

For the next examples, let $(d_n)_{n \in \N}$ be a sequence of natural numbers  such that $d_0 = 0$ and $d_n + n <  d_{n+1}$ for each $n \in \N$.  For every  $j \in \N$ we define 
$$
E_j := \bigcup_{j < n}[d_n - n + j,d_n]. 
$$
\begin{enumerate}
\item[$\rm{III.}$]  As in the first clause, if $1 \leq b \in \N$ satisfies that $ d_{n+1} - (d_n + n) = b$ for every $n \in \N$, then $E_j$ is syndetic for all $j \in \N$. Thus, the filter $\langle \{ E_i : i \in \N \} \cup \cf_r\rangle$ is syndetic and satisfies property $H_3$ (and $H_4$). 

\item[$\rm{IV.}$]  Now, assume that  the sequence $(d_n)_{n \in \N}$ is strictly increasing and  $ d_{n+1} - (d_n + n+1) \xrightarrow[n \to \infty]{} \infty$.  Then,  $E_j$ is not  syndetic for any $j \in \N$. Therefore,  the filter $\langle \{ E_i : i \in \N \} \cup \cf_r\rangle$ is not syndetic and has property $H_3$ (and $H_4$).
  \end{enumerate}
 \end{ejem}
 
 Our next task is to give more  examples on syndeticity and filters with some of the properties $H$'s. To have this done we need to prove an easy lemma. 
  
\begin{lema}\label{sy}  Let $\{p_1, \ldots, p_k\}$ be a set of relatively prime integers and $\{r_1, \ldots, r_k\} \subseteq \N$ such that $0 \leq r_i < p_i$ for every $i \leq k$. Then, the set $\bigcap_{i \leq k}(p_i\N + r_i)$ is syndetic.
\end{lema}

\proof  We shall prove that $\N = \bigcup_{r \leq p_1\cdots p_k}r^{-1}\big(\bigcap_{i \leq k} (p_i\N + r_i)\big)$. Indeed, fix $a \in \N$ and consider the following congruence system:
$$ \left\{ \begin {array} {lcc} 
x \equiv r_1 - a \hspace{0.35cm}\, (mod\,\, p_1)\\
x \equiv r_2 - a\hspace{0.35cm}\,\, (mod\,\, p_2)\\
\hspace{1cm}\vdots\hspace{1.5cm}\vdots\\
x \equiv r_k - a \hspace{0.35cm}\,\, (mod\,\, p_k)\\
 \end {array} \right. 
$$
By the Chinese Remainder Theorem, there is $b \in \N$ so that $b\equiv  r_i - a$ ($mod \  p_i$) for every $1 \leq i \leq k$. Hence, for each $1 \leq i \leq k$ there is $0 \leq \ell_i \leq p_i$ such that $b = \ell_i p_i +  r_i - a$. Set $b = \ell p_1\ldots p_k + r$ where $\ell \in \N$ and $0 \leq r < p_1 \ldots p_k$. For every $1 \leq i \leq k$, we have that $a + r = a + b - \ell p_1 \cdots p_n =  a + \ell_i p_i +  r_i - a  = \ell_i p_i   +  r_i  \in p_i\N + r_i$; that is, $a \in r^{-1}(p_i\N + r_i)$ for every $1\leq i \leq k$.  
\endproof

\begin{ejem}
\begin{enumerate}
\item  Consider the semigroup $(\N,+)$. For every prime natural number $p \in \mathbb{P}$ and $1 \leq i < p$ we define the filter base
 $\mathcal{B}_{p}^i = \{ p^k\N +  i : k \in \N \}$. It is evident from Lemma \ref{sy}   that the filter $\cf_p^i = \langle \mathcal{B}_p^i \cup \cf_r\rangle$ is syndetic. By using equivalence class it is also possible to define $\mathfrak{c}$-many syndetic filters as follows: Fix $p \in \mathbb{P}$ and for every $\varphi \in \{0, 1\}^\N$ we set $\varepsilon_{\varphi(k)} = 0$ if $\varphi(k) = 0$ and  $\varepsilon_{\varphi(k)} = p^k$ if $\varphi(k) = 1$. Then, we define $\mathcal{B}_{\varphi} = \langle \{p\N\} \cup \{ p^{k+1}\N +  \varepsilon_{\varphi(k)} : k \in \N \} \rangle$ which is a syndetic filter.

\item Let $\{ p_i : i \in \N \} \subseteq \mathbb{P}$ be listed in increasing order. Then, we define $F_1 := p_1\N$, $F_2 :=  \big(p_1\N + (p_1 -1)\big) \cap p_2\N$, and for $2 < n \in \N$ we set 
$$
F_n := \big(p_1\N + (n-1)(p_1 - 1)\big) \cap \big(p_2\N + (n-2)(p_2 - 1)\big) \cap  \ldots \cap \big(p_{n-1}\N + (p_{n-1} - 1)\big) \cap p_n\N.
$$
By Lemma \ref{sy}, we know that each $F_n$ is syndetic. Besides, by definition we know that $F_{n+1} + 1 \subseteq F_n$ for all $n \in \N$. 
According to the Chinese Remainder Theorem the family $\{ F_n : n \in \N\}$ has the finite intersection property. Therefore, by Lemma \ref{hss}, the filter $\langle \{ F_i : i \in \N \} \cup \cf_r\rangle$ is syndetic and has property $H_1$ (and $H_2$).

\item Let $\{ p_i : i \in \N \} \subseteq \mathbb{P}$ be listed in increasing order. We proceed to  define $F_1 := p_1\N$, $F_2 :=  \big(p_1\N + 1\big) \cap p_2\N$, and for each  $2 < n \in \N$ we define 
$$
F_n := \big(p_1\N + n-1)\big) \cap \big(p_2\N + n-2)\big) \cap  \ldots \cap \big(p_{n-1}\N +   1)\big) \cap p_n\N.
$$
From Lemma \ref{sy} we obtain that each $F_n$ is syndetic. By definition, we observe that $F_{n+1}  \subseteq F_n +1$ for all $n \in \N$. 
According to the Chinese Remainder Theorem the family $\{ F_n : n \in \N\}$ has the finite intersection property. Therefore, by Lemma \ref{hss}, the filter $\langle \{ F_i : i \in \N \} \cup \cf_r\rangle$ is syndetic and has property $H_3$ (and $H_4$).
   \end{enumerate}
 \end{ejem}

\medskip

In the paper  \cite[Ex. 2.2.1]{tse}, a filter $\cf$ on a semigroup $S$ is called {\it almost invariant} if for every $F \in \cf$ 
we have that $\{ s \in S : Fs^{-1} \in \cf \} \in \cf$.  We rename this notion by {\it left almost invariant} which allows us to say that  a filter $\cf$ is called  
{\it right almost invariant}  if $\{ s \in S : s^{-1}F \in \cf \} \in \cf$ for all $F \in \cf$. Theorem \ref{masmenos} implies that having Property $H_1$ implies   right almost invariance and   having Property $H_2$ implies   left almost invariance.    Let us construct a right almost invariant filter without property $H_1$:

\medskip

Consider the semigroup $(\N,+)$. For every $j \in \N$, we define $G_j := \{ 2n : j < n \}$ and set $\mathcal{G} : = \langle  \{ G_j : j \in \N \} \cup \cf_r \rangle$. 
Notice that  $\{ 2n : n \in \N \} \in \mathcal{G}$. Suppose that $G_i \subseteq k^{-1}G_j $ for some $i, j, k \in \N$. Then, $2n = k + 2m$ for some $i < m$ and $j < n$  which implies that $k$ is an even natural number.  Besides, let us show that $(2k)^{-1}G_j  \in \mathcal{G}$ for every $k, j \in \N$. Indeed,
$$
x = 2n \in G_{k+j}  \Leftrightarrow x = 2k + 2(n-k) \ \text{and} \ n > k+j \Leftrightarrow  x \in (2k)^{-1}G_j.
$$
This shows that $G_{k+j}  \subseteq (2k)^{-1}G_j$ and hence $(2k)^{-1}G_j \in \mathcal{G}$. So,, for every $G \in \mathcal{G}$, we have that $\{ n \in \N : n^{-1}G \in \mathcal{G} \} = \{ 2n : n \in \N \} \in \mathcal{G}$. Therefore, $ \mathcal{G}$ is right almost invariant and does not have property $H_1$.

\section{Filter operations and $H's$ properties}

In this section, we shall study the behavior of the product of two filters under the  $H$'s properties.  Given a semigroup $(S,\circ)$,  the first example of a operation of two filters $\cf$ and $\cg$ on $S$ is the filter $\cf \circ \mathcal{G} :=\langle \{ F \circ G : F \in \cf \ \text{and} \ G \in \cg \} \rangle$, but depending on the operation this filter could be fixed.  This  suggests to include fixed  filters in this section. 

\begin{teo}\label{proestandart} Let $\cf$ be a filter on a semigroup $S$..
\begin{enumerate}
\item If $\cf$ has property $H_1$, then $\cf \circ \mathcal{G}$ has property $H_1$ for every filter $\cg$ on $S$. 

\item If $\cg$ has property $H_2$, then $\cf \circ \mathcal{G}$ has property $H_2$ for every filter $\cf$ on $S$. 

\item If $\cg$ has property $H_3$, then $\cf \circ \mathcal{G}$ has property $H_3$ for every filter $\cf$ on $S$. 

\item If $\cf$ has property $H_4$, then $\cf \circ \mathcal{G}$ has property $H_4$ for every filter $\cg$ on $S$. 
\end{enumerate}
\end{teo}
 
\proof The proofs  follow from the facts $(s^{-1}F) \circ G \subseteq s^{-1}(F \circ G)$,  $F \circ (Gs^{-1})  \subseteq (F \circ G)s^{-1}$, $s(F \circ G) =
(sF)G$ and $(F \circ G)s = F(Gs)$ for every $s \in S$ and $F, G \subseteq S$. 
\endproof 
\medskip

Next, we  recall  the extension of the semigroup operation to an operation of filters (for more details the reader is referred to  \cite[Th. 4.12(b)]{hs}).
  
  \begin{defi} Let $S$ be a semigroup. The product of two filters  $\cf$ and $\mathcal{G}$  on $S$ is defined by
$$
\cf \cdot \mathcal{G}:= \{ A \subseteq S : \{ s \in S : s^{-1}A \in \mathcal{G}\} \in \cf \}.
$$
\end{defi}

It is not difficult to see that $\cf \cdot \mathcal{G}$ is a filter (see \cite[Th. 4.12(b)]{hs}). We know that each $s \in S$ can be identified with the ultrafilter
$\hat{s} =\{ F \subseteq S : s \in F\}$ and $\hat{s} \cdot \hat{t}  = \hat{st}$ for every $s, t \in S$. We assert that there is not a general relationship between the filters $\cf \circ \mathcal{G}$ and $\cf \cdot \mathcal{G}$.

\begin{propo} Let $\cf$ be a filter on a semigroup $S$. 
If $\cf$ has property $H_1$, then $\cf \circ \cg  \subseteq \cf \cdot \big(\cf \circ \mathcal{G}\big)$  for every filter $\cg$ on $S$. 
\end{propo}

\proof  Suppose that $\cf$ has property $H_1$. Let $F \in \cf$ and $G \in \cg$. Since $\cf$ has property $H_1$, 
we must have that $s^{-1}F \in \cf$ for all $s \in S$ and hence $S = \{ s \in S : s^{-1}(FG) \in \cf \circ \cg \} \in \cf$. That is, 
 $FG \in \cf \cdot \mathcal{G}$.
\endproof

\begin{teo}\label{pro} Let $\cf$ be a filter on a semigroup $S$..
\begin{enumerate}
\item If $\cf$ has property $H_1$, then $\cf \cdot \mathcal{G}$ has property $H_1$ for every filter $\cg$ on $S$. 

\item If $\cg$ has property $H_2$, then $\cf \cdot \mathcal{G}$ has property $H_2$ for every filter $\cf$ on $S$. 

\item If $\cg$ has property $H_3$, then $\cf \cdot \mathcal{G}$ has property $H_3$ for every filter $\cf$ on $S$. 

\item If $\cf$ has property $H_4$, then $\cf \cdot \mathcal{G}$ has property $H_4$ for every filter $\cg$ on $S$. 
\end{enumerate}
\end{teo} 

\proof 
$(1)$. Assume that $\cf$  has the property $H_1$. Fix $A \in \cf \cdot \mathcal{G}$ and $s \in S$. Then, we have that  $F:= \{t \in S : t^{-1}A  \in \mathcal{G} \} \in \cf$ and hence $s^{-1}F \in \cf$. Now, if $t \in s^{-1}F$, then $st \in F$ and hence $(st)^{-1}A = t^{-1}(s^{-1}A)  \in \mathcal{G}$. 
That is, $s^{-1}F \subseteq \{ t \in S : t^{-1}(s^{-1}A) \in \mathcal{G} \} \in \cf$. So $s^{-1}A \in \cf \cdot \mathcal{G}$.

\medskip

$(2)$. Assume that $\cg$  has   property $H_2$. Fix $A \in \cf \cdot \mathcal{G}$ and $s \in S$. By definition, we know that $F:= \{t \in S : t^{-1}A  \in \mathcal{G} \} \in \cf$. If $t \in F$, then $t^{-1}A \in \cg$ and then $t^{-1}As^{-1} \in \cg$. This,  shows $F \subseteq \{ t \in S : t^{-1}(As^{-1}) \in \mathcal{G} \}$. This implies that
$As^{-1} \in \cf \cdot \mathcal{G}$. Therefore, $\cf \cdot \mathcal{G}$ has property $H_2$.

\medskip

$(3)$. Assume that $\cg$  has the  property $H_3$. 
Fix $A \in \cf \cdot \mathcal{G}$ and $s \in S$. By definition, we know that $F:= \{t \in S : t^{-1}A  \in \mathcal{G} \} \in \cf$. Observe that
$(t^{-1}A)s \subseteq t^{-1}(As) \in \cg$ for every $t \in F$. Thus, we obtain that  $\{t \in S : t^{-1}(As)  \in \mathcal{G} \} \in \cf$ and so $As \in \cf \cdot \cg$.

\medskip

$(4)$. Assume that $\cf$  has the property $H_4$. Fix $A \in \cf \cdot \mathcal{G}$ and $s \in S$. We know that  $F:= \{t \in S : t^{-1}A  \in \mathcal{G} \} \in \cf$ and  $sF \in \cf$.  Notice that $t^{-1}A \subseteq (st)^{-1}(sA) \in \cg$ for all $t \in F$. Hence, $sF \subseteq \{ r \in S : r^{-1}A \in \cg \} \in \cf$. Therefore, $sA \in \cf \cdot \cg$.
\endproof

Consider the semigroup $(\N,+)$. Theorem \ref{pro} allows to produce $2^\mathfrak{c}$ many filters with property $H_1$ on $\N$ by fixing a filter  $\cf$ with property $H_1$ and take all the products  $\cf \cdot \mathcal{G}$  for an arbitrary filter $\mathcal{G}$.   An analogous construction is obtained for the case $H_3$.

\medskip

Our next task is to analyze the $H$'s properties on filters obtained by the following operations.

\begin{defi} Let $S$ be a semigroup, $\{P_n : n \in \N\}$ be a partition of  $S$ in infinite subsets and $\{ \cf_n : n \in \N \}$ be a sequence of filters on $S$ such that   
$P_n \in \cf_n$ for each $n \in \N$. If $\cf$ is a filter on $\N$ Then we define the filter sum
$$
\sum_{\cf}\cf_n := \{ F \subseteq S : \{ n \in\N : F \cap P_n \in \cf_n \} \in \cf \}.
$$
In the particular case when $\cf = \{\N\}$, we simply write $\sum_{n \in \N}\cf_n$ instead of $\sum_{\{\N\}}\cf_n$ and we remark that 
$$
\sum_{n \in \N}\cf_n := \{ F \subseteq S : \forall n \in\N \big(  F \cap P_n \in \cf_n \big) \}.
$$
In the notation $\sum_{\cf}\cf_n$, it will be  always assumed that $\cf$ is a filter on $\N$ and there is a partition $\{P_n ; n \in \N\}$  of infinite subsets of $S$ so that 
 $\cf_n$ is  a filter on $S$ with $P_n \in \cf_n$ for every $n \in \N$.
\end{defi}

\begin{propo} Let $S$ be a semigroup and let  $\sum_{\cf}\cf_n$ be a filter sum. Fix $i \in \{1, 2, 3, 4\}$. Then, we have that  $\sum_{\cf}\cf_n$  has property $H_i$ if and only if  $\cf_n$ has property $H_i$ for every $n \in \N$. 
\end{propo}

\proof  It suffices to prove the equivalence only  for property $H_1$.

\smallskip

Necessity. Assume that $\sum_{n \in \N}\cf_n$ has property $H_1$ Suppose that there is $m \in \N$ for which $\cf_m$ does not have
property $H_1$. Then,  we can find  $s_m \in S$ and $F_m \in \cf_m$ such that $s_mE\not \subseteq F_m$ for all $E \in \cf_m$.
Set  $F : = (F_m \cap P_m) \cup \big(\bigcup_{n \in \N \setminus \{m\}}P_n\big) \in \sum_{n \in \N}\cf_n$. By hypothesis,  we may find $G \in \sum_{n \in \N}\cf_n$ so that $s_m G \subseteq F$. Hence,  $s_m (G  \cap P_m)  \subseteq F_m$ and $(G  \cap P_m) \in \cf_m$ which is a contradiction.
 
\smallskip

 Sufficiency.  Let $F \in \sum_{\cf}\cf_n$ and $s \in S$. By definition, we know that $G := \{ n \in \N : F \cap P_n \in \cf_n \} \in \cf$. By hypothesis,  for every  $n \in G$ there is $E_n \in \cf_n$ such that $sE_n \subseteq F \cap P_n$, this is possible since $F\cap P_n \in \cf_n$.  Hence, $E := \bigcup_{n \in G}E_n  \in \sum_{\cf}\cf_n $  and  $sE \subseteq F$. This shows that $\sum_{\cf}\cf_n$ has property $H_1$.
\endproof

\section{Some noteworthy points of semigroup actions}

In this last section, we mainly study recurrence like properties in semigroup actions by using filters on the semigroup. We also give several examples of 
semigroup actions having a countable compact metric space as a phase space. To define actions on  these type of spaces we shall use the following notation.
 
 \medskip
 
 For every $k \in \N$, the ordinal space $[0,\omega^k+1]$ will identified with the following suitable subset $\Sigma_k = \bigcup_{ j \leq k}D_j$ of $\mathbb{R}$ where:
\begin{enumerate}
\item[$\bullet$]  $D_0 = \{x\}$ and $D_1 = \{ x_i : i \in \N\}$;

\item[$\bullet$]  $x_{i} \xrightarrow[i \to \infty]{}  x$;

\item[$\bullet$]  for each $1 < j \leq k$,  $D_j = \{ x_{i_1,\ldots,i_{j}} : \{ i_1,\ldots,i_{j}\} \subseteq \N \}$; and

\item[$\bullet$]   $x_{i_1,\ldots,i_{j}} \xrightarrow[i_j \to \infty]{}  x_{i_1,\ldots,i_{j-1}}$ for every  $1<j \leq k$ and $\{ i_1,\ldots,i_{j-1}\} \subseteq \nat$.
\end{enumerate}

\medskip

Let us recall the convergence with respect to an ultrafilter: Given a sequence $(x_i)_{i \in I}$ of points of a compact space $X$ where $S$ is an infinite set, for  an ultrafilter $\mathcal{U}$ on $I$, we say that $x =   \mathcal{U}-\lim_{i \in I}x_i$ if for every $V \in \mathcal{N}$ we have that $\{ i \in I : x_i \in V \} \in \mathcal{U}$.
Every sequence $(x_i)_{i \in I}$ in a compact space $X$ has a unique $\mathcal{U}$-limit point for any ultrafilter $\mathcal{U}$ on $I$.
The following lemma offers some elementary properties of $\omega$-limit sets involving filters.

\begin{lema}\label{omega} Let $\mu: S \times X \to X$ an action  and $\cf$ be a filter on $S$. 
\begin{enumerate}
\item If $\emptyset \neq Y \subseteq X$, then for every open set $U$ that contains $\omega_\mu(Y,\cf)$ we have that 
$$
\{ s \in S : sY \subseteq U\} \in \cf.
$$
\item If $\cb$ is a filter base of $\cf$, then $\emptyset \neq \omega_\mu(Y,\mathcal{B}) = \omega_\mu(Y,\mathcal{F})$ for every $\emptyset \neq Y \subseteq X$.

\item For every filter base $\mathcal{B}$ we have that 
$$
\omega_\mu(x,\mathcal{B}) = \{ z \in X : \ \text{there is an ultrafilter} \ \mathcal{U} \ \text{on}  \ S \ \text{so that} \ z = \mathcal{U}-\lim_{s \in S}\mu_s(x)  \ \text{and} \ \mathcal{B} \subseteq \mathcal{U}  \}
$$ 
for each $x \in X$.

\item For every ultrafilter $\mathcal{U}$ on $S$, we have that $|\omega_\mu(x,\mathcal{U})|= 1$ for every $x \in X$.

\item $y \in \omega_\mu(x)$ if and only if there is an infinite sequence $(s_n)_{n \in \N}$ in $S$ such that $s_nx \xrightarrow[n\to \infty]{} y$. 
\end{enumerate}
\end{lema}

\proof  $(1)$. Suppose that $\omega_\mu(Y,\cf) \subseteq U$ where $U$ is an open subset of $X$. Since $\omega_\mu(Y,\cf) = \bigcap_{F \in \cf}\overline{FY}\subseteq U$, then there is $E \in \cf$ so that $EY \subseteq \overline{EY} \subseteq U$ and hence $E \subseteq  \{ s \in S : sY \subseteq U\} \in \cf$.

\medskip

Clause $(2)$  is evident.

\medskip

$(3)$.  Fix  $z \in \omega_\mu(x,\mathcal{B}) = \bigcap_{B \in \mathcal{B}} \overline{Bx}$. For every $V \in \mathcal{N}(z)$ and $B \in \mathcal{B}$, we define
$G(V,B) = \{ s \in B :  sx \in V\}$ which is nonempty and $G(V,B) \subseteq B$. Consider the family $\mathcal{G} := \{  G(V,B) : V \in \mathcal{N}(z) \ \text{and} \ B \in \mathcal{B}\}$. We claim that
$\mathcal{G}$ has the finite infinite intersection property. Indeed, suppose that $V_1,\ldots, V_\ell  \in \mathcal{N}(z)$ and  $B_1,\ldots, B_\ell \in \mathcal{B}$. Set $V = \bigcap_{i \leq \ell}V_i$ and find $B \in \mathcal{B}$ so that $B \subseteq \bigcap_{i \leq \ell}B_i$. It is then evident that $G(V,B) \subseteq   \bigcap_{i \leq \ell}G(V_i,B_i)$.
Thus, we prove that $\mathcal{G}$ has the finite infinite intersection property.  Next, consider any free ultrafilter  $\mathcal{U}$ that contains $\mathcal{G}$. 
Since $\mathcal{G} \subseteq \mathcal{U}$ and $\mathcal{B}  \subseteq \mathcal{U}$, we then have that $z = \mathcal{U}-\lim_{s \in S} \mu_s(x)$.

Now, suppose that $z = \mathcal{U}-\lim_{s \in S}\mu_s(x)$ where $\mathcal{U}$ is an ultrafilter and $ \mathcal{B}\subseteq \mathcal{U}$. It is then evident that $z \in  \bigcap_{F \in \mathcal{U}} \overline{Fx} \subseteq \bigcap_{B \in \mathcal{B}} \overline{Bx} = \omega_\mu(x,\mathcal{B})$. 

\medskip

Clause $(4)$ follows from clause $(3)$ and clause $(5)$ is evident. 
\endproof

 Let us next  state three standard notions related to  recurrence  (for more information about  types of recurrence see \cite{at}, \cite{fu} and \cite{tozatti}). To have this done, we need to recall the following special set:  

\medskip

Given a semigroup action $\mu: S \times X \to X$ and $\cb \subseteq \mathcal{P}(S)$, we recall that the $\mathcal{B}$-{\it prolongational limit set} of $x \in X$ is the set
$$
J_\mu(x,\mathcal{B}) := \bigcap_{B \in \mathcal{B}} \bigcap_{V \in \mathcal{N}(x)} \overline{BV}.
$$
It is evident that $\omega_\mu(x,\mathcal{B}) \subseteq J_\mu(x,\mathcal{B})$.

\medskip

\begin{defi}\label{recurrent}  Let $\mu: S \times X \to X$ be an action, $x \in X$ and $\cb \subseteq \mathcal{P}(S)$. 
\begin{enumerate}
\item  A point $x $ is  said to be {\it $\cb$-recurrent} if $x \in \omega_\mu(x,\cb)$.

\item  A point $x $ is  said to be   {\it weakly  $\cb$-recurrent}  if for every $V \in \mathcal{N}(x)$ we have that 
$$\{ s \in S : sV \cap V \neq \emptyset \} \in \cb.$$

\item  A point $x $ is  said to be    {\it $\cb$-nonwandering} if $x \in J_\mu(x,\cb)$.
\end{enumerate}
\end{defi}

 The connections among the previous notions have been proved in \cite[Th. 3.1]{tozatti}, but we include some proofs of the connections in the context filters. 

\begin{lema}\label{eqrecurrent}  Let $\mu: S \times X \to X$ be an action, $x \in X$ and  $\cf$ a filter on $S$. 
\begin{enumerate}
\item $x $ is  $\cf$-recurrent if and only if there is an ultrafilter $ \mathcal{U}$ on  $S$ so that $x = \mathcal{U}-\lim_{s \in S}\mu_s(x)$ and $\mathcal{F} \subseteq \mathcal{U}$.

\item If $x $ is  $\cf$-recurrent, then $x$ is  weakly $\cf^+$-recurrent.

\item If $x$ is  weakly $\cf$-recurrent, then $x$ is $\cf^+$-nonwandering.

\item If  $x$ is $\cf$-nonwandering, then $x$ is  weakly $\cf^+$-recurrent.

\item If $\cf$ is an ultrafilter on $S$, then  $x$ is weakly $\cf$-recurrent if and only if  $x$ is $\cf$-nonwandering.

\item If $\cf$ is an ultrafilter on $S$, then every $\cf$-recurrent point is  weakly $\cf$-recurrent.
\end{enumerate}
\end{lema}

\proof Clause $(1)$ follows directly from Lemma \ref{omega}(3) and clause $(2)$ is evident,  $(5)$ follows from $(3)$ and $(4)$, and $(6)$ follows from $(2)$. 

\smallskip

$(3)$.  Fix $V \in \mathcal{N}(x)$. By assumption, we know that
$E:= \{ s \in S : sV \cap V \neq \emptyset \} \in \cf$. Now, if $F \in \cf^+$, then there is $s \in E \cap F$ and so
$\emptyset \neq sV \cap V \subseteq FV \cap V$. Thus, we obtain that 
$x \in \bigcap_{F \in \mathcal{F}^+} \bigcap_{V \in \mathcal{N}(x)} \overline{FV}$. 

\smallskip

$(4)$. Fix $V \in \mathcal{N}(x)$. Suppose that  $G:= \{ s \in S : sV \cap V \neq \emptyset \} \notin \cf^+$. Then, there is
$F \in\cf$ so that $F \cap G = \emptyset$. Since $x \in \overline{FV}$, we must have that there is $s \in F$ for which $\emptyset \neq sV \cap V$  which is a contradiction. So, $G \in \cf^+$. Therefore, $x$ is weakly $\cf^+$-recurrent.
\endproof

It is evident that  every weakly $\cf$-recurrent point  is weakly $\cf^+$-recurrent, but the next example shows that these two concepts are distinct.

\begin{ejem}\label{antif}  The phase space will be two disjoint copies of $\Sigma_1$ which is denoted by   $X = D_0 \cup D_1$ where $D_0 = \{x_0\} \cup \{ x_{0,i} : i \in \N\}$ and $D_1 = \{x_1\} \cup \{ x_{1,i} : i \in \N\}$ are two convergent sequence in $\R$ so that one is after the other in the Euclidian order. Define  the function $f: X \to X$ by 
\begin{enumerate}
\item  $f(x_0) = x_1$ and $f(x_1) = x_0$; and

\item  $f(x_{0,i}) = x_{1,i}$ and $f(x_{1,i}) = x_{0,i}$ for every $i \in \N$.
\end{enumerate}
Evidently, we have that $f$ is continuous.  For every $k \in \N$, we define $B_k:= \{ 4i : k \leq i \in \N\} \cup \{6i + 1: k \leq i \in \N\}$. Consider the filter $\cf := \langle \{ B_k : k \in \N\} \cup \cf_r \rangle$.  It is clear that $2\N$, $2\N+1\in \cf^+$ and if  $V \in \mathcal{N}(x_0)$ and $V \subseteq D_0$, then 
$\overline{2\N V} \subseteq D_0$ and $\overline{(2\N +1)V} \subseteq D_1$. Hence, we have that $J_\mu(x_0,\mathcal{F}^+) = \emptyset$ and $J_\mu(x_0,\mathcal{F}) =\{x_0, x_1\}$ which means that $x_0$ is $\cf$-nonwandering. From the fourth clause  of the previous lemma, we have that $x_0$ is weakly $\cf^+$-recurrent but it is not weakly $\cf$-recurrent since $\{ n \in \N : V \cap f^n(V) \neq \emptyset \} = 2\N \notin \cf$. 
\end{ejem}

In the next example, we shall give an $\cf_r$-nonwandering point that  is weakly $\cf_r$-recurrent  and it is not $\cf_r$-recurrent.

\begin{ejem}\label{wandering} We define a $f: \Sigma_2 \to \Sigma_2$  as follows:
\begin{enumerate}
 \item  $f(x) = x$ and $f(x_0) = x$;

\item  $f(x_i) = x_{i-1}$ for every $1 \leq i  \in \N$;  and

\item  for the isolated points of $\Sigma_2$ we define
$$x_{1,0}\rightarrow x_{0,0} \rightarrow x_{2,0} \rightarrow x_{1,0}$$
$$x_{1,1}\rightarrow x_{0,1} \rightarrow x_{3,0} \rightarrow  x_{2,1}  \rightarrow x_{1,1}$$
$$x_{1,2}\rightarrow x_{0,2} \rightarrow x_{4,0} \rightarrow  x_{3,1}  \rightarrow x_{2,2} \rightarrow x_{1,2} $$
$$ \vdots \ \ \ \ \  \ \ \ \ \vdots \ \ \  \ \ \ \ \ \ \ \vdots$$ 
$$x_{1,j} \rightarrow x_{0,j} \rightarrow  x_{j+2,0} \rightarrow x_{j+1,1} \ldots \rightarrow x_{2,j} \rightarrow x_{1,j}$$
\end{enumerate}
for every $j \in \N$. It is not hard to see that $f$ is continuous. Consider the clopen neighborhood $V := \{ x_{1,j} : j \in \N\} \cup \{x_1\} $ of  $x_1$ in $\Sigma_2$. We know that  $f^n(x_1) = x$ for all $2 \leq n \in \N$. Hence, $\big(\N \setminus \{0\}\big)x_1= \{x\}$ and   $x\not \in V$.  Thus, we have that $x_1$ cannot be $\cf_r$-recurrent. Now, for every $n \in \N$ we set $V_n = \{ x_{1,j} : n \leq j \in \N \} \cup \{x_1\}$ which is an open neighborhood of $x_1$. Besides, we have that $\{ V_n : n \in \N \}$ is a local base at $x_1$. Observe that $f^{j+3}(x_{1,j}) = x_{1,j}$ for all $1 \leq j \in \N$. Hence, for every $n \in \N$ we have that $f^{j+3}(x_{1,j}) = x_{1,j} \in V_n$ for each $j \in \N \setminus n$. Therefore, $x_1$ is $\mathcal{F}_r$-nonwandering. It is not difficult to prove that $x_1$ it is weakly $\cf_r$-recurrent.
\end{ejem} 

 To continue inside the  topic of this section, let us recall the standard notion of uniform  recurrence (see \cite[Def. 1.8]{fu}). 

\medskip

In general, for every nonempty open set $V \subseteq X$  and for every $x \in X$ we define $F_V :=\{ s : sx \in V\}$, and  we set $\mathcal{B}_x := \{  F_V : V \in \mathcal{N}(x) \}$.   Let us remark  that  the family  $\mathcal{B}_x $ could contain the empty set. 

\begin{defi}\label{recu} Let $\mu: S \times X \to X$ be an action. A point $x \in X$ is {\it uniformly recurrent} 
if and only if $F_V$ is left syndetic for every $V \in \mathcal{N}(x)$.  
\end{defi}

Observe from the definition that $x \in X$ is uniformly recurrent if and only if  
$\mathcal{B}_x$ is a filter base that generates a left syndetic filter. The following is an evident remark.   

\begin{propo}\label{ur} Let $\mu: S \times X \to X$ be an action and $x \in X$.  $x \in X$ is uniformly  recurrent if and only if for every $V \in \mathcal{N}(x)$ there is $T \in  [S]^{< \omega}$ such that for each $s \in S$ there is $t \in T$  such that $stx \in V$.
\end{propo}

To wrap up this topic, we are adding the following note:  As an immediate consequence of a characterization of minimal semigroup acton (see \cite[Lemma 1.14]{fu})
we have that if the semigroup action $(X,S,\mu)$ is  minimal, then $A_U := \{ s \in S : \exists x \in U(sx \in U)\}$ is syndetic for every nonempty open subset $U$ of $X$.  

\medskip

In the literature of semigroup actions, there have been some generalizations of periodicity in the context  of discrete dynamical systems to semigroup actions. However, none of the generalizations proposed to date works particularly well. A well known notion of (pre-) periodic point of a semigroup action is the following.

\begin{defi} Let  $\mu: S \times X \to X$ be an action and $x\in X$. 
\begin{enumerate}
\item  $x$ is called {\it eventually periodic} if $|\mathcal{O}_\mu(x)| < \omega$.

\item  $x$ is called {\it periodic} if $|\mathcal{O}_\mu(x)| < \omega$ and $tSx = Sx$  for every $t \in S$.
\end{enumerate}
\end{defi}

A characterization of a periodic point of a discrete dynamical system  given in \cite[Th. 3.5]{GarciaFerreira2012a} is the following: 

\begin{teo}\label{perirecu} Let $(X,f)$ be a discrete dynamical system.
A point $x \in X$ is periodic if and only if there is a syndetic set $A$ of $\N$ such that  $\mu_s(x) \xrightarrow[s \in A]{} x$.
\end{teo}

The notation   $\mu_s(x) \xrightarrow[s \in A]{} x$ means that
for every $V \in \mathcal{N}(x)$ the set $A \setminus \{ s \in A : \mu_s(x) \in V \}$ is finite. 

\medskip

The previous theorem suggests the following notion of periodicity, based on syndeticity.

\begin{defi}  Let  $\mu: S \times X \to X$ be an action. A point $x \in X$ is said to be $s$-{\it periodic} if there is a right syndetic set $A$ of $S$ such that 
$\mu_s(x) \xrightarrow[s \in A]{} x$.
\end{defi}

Given an action  $\mu: S \times X \to X$,  if the set $\{ s \in S: \mu_s(x) = x\}$ is right syndetic, then it is evident that  $x$ is $s$-periodic.
However, in the next example, we will have a $s$-syndetic point $x$ such that  $\mu(s,x) \neq x$ for all $s \in A$ where $A$ is the right syndetic set witnessing the $s$-syndeticity of $x$. To have this done, we recall a classical example of a semigroup action.

\medskip 

We know that  $C(X,X) :=\{ f: X \to X : f \ \text{is continuous}  \}$ is a semigroup with the composition of functions. Moreover, if $S \subseteq C(X,X)$ is a subsemigroup, then the function $\mu: S \times X \to X$ given by $\mu(f,x) = f(x)$ for every $(f,x) \in S \times X$ is a semigroup action.

\begin{ejem}\label{syn} Consider the space $\Sigma_1 = \{x \} \cup \{ x_n : n \in \N\}$. For every $n \in \N$, we define $f_n: \Sigma_1\to \Sigma_1$ as follows:
\begin{enumerate}
 \item[$\bullet$]  $f_n(x) = x_n$; and

\item[$\bullet$]  $f_n(x_m) = x_{m}$ for every $m, n  \in \N$ with $m \leq n$;  and

\item[$\bullet$]  $f_n(x_m) = x_n$ for every $m, n  \in \N$ with $n < m$.
\end{enumerate}
It is evident that $f_n$ is continuous for every $n \in \N$. Besides, for every $m, n \in \N$ we have that 
\begin{enumerate}
\item[$\bullet$] $f_m \circ f_n = f_n$ whenever $n \leq m$; and 

\item[$\bullet$] $f_m \circ f_n = f_m$ whenever $m < n$. 
\end{enumerate}
 It is clear that  $S = \{ f_n : n \in \N \} \cup \{ I: \Sigma_1 \to \Sigma_1\}$ is a semigroup,  where $I: \Sigma_1 \to \Sigma_1$ 
 is the identity function,  and $\mu: S \times \Sigma_1 \to \Sigma_1$  given by $\mu(f,x) = f(x)$ for every $(f,x) \in S \times \Sigma_1$ is a semigroup action. 
 Notice that $S$ is syndetic since it contains the identity function
 and $\mu(f_n,x) = x_n \xrightarrow[n \in \N]{} x$. Therefore, $x$ is $s$-periodic and has infinite orbit.
\end{ejem}
 
 In Example \ref{syn}, we have an example of a $s$-syndetic point that it is not periodic since it has infinite orbit. An example of a periodic point which is not $s$-periodic is
 the following.
 
 \begin{ejem} Set $\Sigma_1 =\{x\} \cup \{ x_n : n \in \N \}$ and define $f: \Sigma_1 \to \Sigma_1$ as follows:
 \begin{enumerate}
 \item[$\bullet$]  $f(x_0) = x_1$ and $f(x_1) = x_0$; 

\item[$\bullet$]  $f(x_n) = x_{n}$ for every $1 \leq n  \in \N$;  and

\item[$\bullet$]  $f(x) = x$.
\end{enumerate}
Let $S = (\N \setminus \{0\},+)$ which is a semigroup without identity. Consider the semigroup action $\mu: S \times \Sigma_1 \to \Sigma_1$ defined by
$\mu(n,y) = f^n(y)$ for every $y \in \Sigma_1$. Notice that  $\mathcal{O}_\mu(x_0) = \{x_0, x_1\}$ and $f^{2n}(x_0) = x_0$, $f^{2n}(x_1) = x_1$, $f^{2n+1}(x_1) = x_0$ and $f^{2n+1}(x_0) = x_1$ for every $n \in \N$. Hence, we deduce that $f^n \big(\mathcal{O}_\mu(x_0)\big) = \mathcal{O}_\mu(x_0)$ for all $n \in \N$.  Therefore, $x_0$ is periodic and it cannot be $s$-syndetic since $S$ does not have syndetic subsets. 
 \end{ejem}
 
 The following characterizations of periodicity follows from Theorem \ref{perirecu}.
 
\begin{coro}\label{peri} Let $(X,f)$ be a discrete dynamical system. The following conditions are equivalent for a $x \in X$.
\begin{enumerate}
\item[$(i)$] $x$ is periodic.

\item[$(ii)$] $x$ is $s$-periodic.

\item[$(iii)$] $\{n \in \N : 0 < n \ \text{and} \ f^n(x) = x \} \neq \emptyset$.

\item[$(iv)$] $\{n \in \N :  f^n(x) = x \}$ is a syndetic subset of $\N$.
\end{enumerate}
\end{coro}

The equivalences of the previous corollary does not hold in the context of  semigroup actions. In fact, conditions $(i)$ and $(ii)$  are not equivalent by the two previous examples. Let us give next a couple of others examples.

\begin{ejem}
\begin{enumerate}
\item Consider the space $\Sigma_1 = \{ x_n :  n \in \N \} \cup \{x\}$ and the action $\mu: (\N,\vee) \times \Sigma_1 \to \Sigma_1$ defined by $\mu(m,x) = x$ and $\mu(m,x_n) = x_{m \vee n}$ for every  $m, n \in \N$. It is evident that $\mu$ is a semigroup action. Now,  set $A:= 
\{ m \in \N : \mu_m(x_0) = x_0 \} = \{ 0\}$. Hence, we have that condition $(iii)$ of Corollary \ref{peri} holds  and  condition $(iv)$ does not hold since  $A$ cannot be syndetic.
Also condition $(i)$  does not hold since  $\mathcal{O}_\mu(x_0) = \{ x_n :  n \in \N\}$.  

\item  Consider the space $\Sigma_1 = \{ x_n : n \in \N \} \cup \{x\}$ and the action $\mu: S_\omega \times \Sigma_1 \to \Sigma_1$ defined by
$\mu(\sigma,x) = x$ and $\mu(\sigma,x_n) = x_{\sigma(n)}$ for every $\sigma \in S_\omega$ and $n \in \N$. Let $A := \{ \gamma \in S_\omega : \mu_\gamma(x_0) = x_0\} = \{ \gamma \in S_\omega : \gamma(0) = 0\}$. Let us prove that $A$ cannot be right syndetic. Indeed, if $\gamma_1, \ldots, \gamma_k \in S_\omega$, then it is possible to find $\sigma \in S_\omega$ so that $\gamma_i(0 ) \neq \sigma(0)$ for all $i \leq k$. It then follows that 
$\sigma \notin \bigcup_{i \leq k}\gamma^{-1}_iA$. Observe that  $\mathcal{O}_\mu(x_0) = \{ x_n : n \in \N\}$. Thus, condition $(iii)$ of Corollary \ref{peri}  does not imply 
$(iv)$.
\end{enumerate}
\end{ejem}

Next, we give a result related to the Corollary \ref{peri}.

\begin{teo}  Let  $\mu: S \times X \to X$ be an action. If $x \in X$ is $s$-periodic, then 
\begin{enumerate}
\item[$\bullet$] $\{ s \in S : \mu_s(x) = x\} \neq \emptyset$; and 

\item[$\bullet$] $x \in \mathcal{O}_\mu(y)$ for every $y \in \omega_\mu(x)$. 
\end{enumerate}
Besides, if  $S$ is commutative, then every point of the orbit $\mathcal{O}_\mu(x)$ is $s$-syndetic. 
\end{teo}

\proof  Without loss of generality, we may assume that $S$ does not have an identity element. Let $A$ be a right syndetic subset of $S$ such that $\mu_s(x) \xrightarrow[s \in A]{} x$.  Put  $S = \bigcup_{1\leq i \leq k}t_i^{-1}A$ where $t_1, \ldots, t_k \in S$. 
Since $A$ is infinite, there is $1 \leq i \leq k$ such that $A \cap \big(t_i^{-1}A\big)$ is infinite. Take an infinite set 
$\{ s_n : n \in \N\} \subseteq A$ such that   $t_is_n \in A$ for every $n \in \N$.  Then, we have that $\mu(s_n,x) \xrightarrow[n \to \infty]{} x$  and $\mu(t_is_n,x) \xrightarrow[n \to \infty]{} \mu(t_i,x) = \mu_{t_i}(x)$ which implies that $\mu_{t_i}(x)= x$. 

Fix $y \in \mathcal{O}_\mu(y)$ and a sequence $(s_n)_{n \in \N}$ in $S$ such that $\mu(s_n,x) \xrightarrow[n \to \infty]{} y$. Without loss of generality, we may assume that $\{ s_n : n \in \N \} \subseteq t_j^{-1}A$ for some $1 \leq j \leq k$. Then, we have that  $t_js_n \in A$, for all $n \in \N$, and hence
$\mu(t_js_n,x) \xrightarrow[n \to \infty]{} x$. As $\mu(t_js_n,x) \xrightarrow[n \to \infty]{} t_jy$, we must have that $t_jy = x$.

Suppose that $S$ is commutative. Let $y \in \mathcal{O}_\mu(x)$ and choose $r \in S$ so that $\mu_r(x) = y$.  Since $\mu(s,x) \xrightarrow[s \to A]{} x$, we must have that
$$ 
\mu(s,y)  =  \mu(s,\mu(r,x)) = \mu(sr,x) = \mu(rs,x)   \xrightarrow[s \to A]{} \mu(r,x) = y. 
$$
Therefore, $y$ is $s$-periodic.
 \endproof

Unfortunately, we could not find an example of a semigroup action $\mu: S \times X \to X$  for which $S$ is not commutative,  there is an $s$-periodic point $x \in X$ and there is $y \in \mathcal{O}_\mu(x)$ which is not $s$-periodic.

\medskip

We finish with the next example.

\begin{ejem}  Let us consider $S := \{ \sigma \in S_\omega  : \sigma(0), \sigma (1)) \in \{0, 1\}\}$  as a subsemigroup of $S_\omega $, the space  $\Sigma_1 = \{ x_n : n \in \N \} \cup \{x\}$ and the action $\mu: S \times \Sigma_1 \to \Sigma_1$ defined by
$\mu(\sigma,x) = x$ and $\mu(\sigma,x_n) = x_{\sigma(n)}$ for every $\sigma \in S$ and $n \in \N$. Let $A := \{ \sigma \in S : \mu_\sigma(x_0) = x_0\} = \{ \sigma \in S : \sigma(0) = 0\}$. Define $\gamma \in S$ as $\gamma(0) = 1$, $\gamma(1) = 0$ and $\gamma(n) = n$ for every $2 \leq \N$. Observe that $S = \gamma^{-1}A \cup A = A\gamma^{-1} \cup A $. That is, $A$ is syndetic. This shows that $x_0$ is $s$-periodic and notice that 
$\mathcal{O}_\mu(x_0) = \{x_0, x_1\}$. Similarly, we may show that $x_1$ is $s$-periodic and observe that $S$ is not commutative.
\end{ejem}

\bibliographystyle{amsplain}


\end{document}